\documentclass[11pt]{article}

\usepackage[a4paper, total={6in, 8in}]{geometry}
\usepackage[hidelinks]{hyperref}
\usepackage[english]{babel}
\usepackage[utf8x]{inputenc}
\usepackage{amsmath,amssymb}
\usepackage{graphicx}
\usepackage{float}
\usepackage[colorinlistoftodos]{todonotes}
\usepackage{natbib}
\usepackage{tabularx}
\usepackage{booktabs}  
\usepackage{multirow}
\usepackage{fullpage}
\usepackage{fontawesome}
\usepackage{attachfile}
\usepackage{subcaption} 
\usepackage{amsmath}  
\usepackage{amsthm}
\usepackage{makecell} 
\usepackage{comment}
\usepackage{xcolor}
\usepackage{appendix} 
\usepackage[dvipsnames]{xcolor} 

\definecolor{darkred}{rgb}{0.5,0.0,0.0}
\definecolor{purple4}{RGB}{76,0,153} 
    
\newtheorem{lemma}{Lemma}
\newtheorem*{lemma*}{Lemma}
\newtheorem{thm}{Theorem}
\newtheorem*{thm*}{Theorem}
  
\newtheorem{prop}{Proposition}
\newtheorem{corol}{Corollary}
\theoremstyle{remark}
\newtheorem{remark}{Remark}
\theoremstyle{definition}
\newtheorem{assumption}{Assumption}

\newcommand{\proofparagraph}[1]{\bigskip\noindent\textsl{#1}}

\title{Geometric median and missing data}
\author{Paul Guillot$^{1,2}$, Antoine Godichon-Baggioni$^{1}$, Stéphane Robin$^{1}$ and Laure Sansonnet$^{3}$}
\date{}

\begin{document}

\maketitle

\bigskip

\noindent $^{1}$ Sorbonne Université, Université Paris Cité, CNRS, Laboratoire de Probabilités, Statistique et Modélisation, LPSM, F-75005 Paris, France \\ 
   
\noindent $^{2}$ CREST, CNRS, ENSAE, IP Paris, Palaiseau, France \\

\noindent $^{3}$ Université Paris-Saclay, AgroParisTech, INRAE, UMR MIA Paris-Saclay, 91120, Palaiseau, France

\bigskip

\begin{abstract}
We consider the online estimation of the geometric median of a random vector in $\mathbb{R}^d$ when observations are subject to missing coordinates. Extending complete-data stochastic approximation strategies to the incomplete-data setting is non-trivial: imputation-based schemes generally introduce estimation bias, while orthogonal projection onto the observed coordinates can compromise the identifiability, uniqueness, twice differentiability and local strong convexity of the underlying objective function. To address these issues, we formulate a stochastic gradient framework that operates directly on the observed entries without prior imputation, accommodating general missing-data mechanisms such as missing completely at random (MCAR) and missing at random (MAR). We establish sufficient conditions on the observation pattern to guarantee the existence and uniqueness of the target parameter. Under these assumptions, we prove the almost sure consistency of both the recursive estimator and its Polyak--Ruppert averaged counterpart. Furthermore, we establish higher-order moment bounds to control nonlinear remainder terms, derive explicit non-asymptotic $L^2$ convergence rates, and prove the asymptotic normality of the averaged estimator. Those results hold without twice differentiability and local convexity of the objective function. We also provide an explicit characterization of its asymptotic covariance matrix, highlighting how the missingness structure governs statistical efficiency. Finally, we illustrate the performance and robustness of the proposed estimators through simulation studies and an application to real data.
\end{abstract}

\section{Introduction}\label{sec:introduction}

The geometric median generalizes the classical univariate median to higher-dimensional vector spaces. For a random vector $X$ taking values in $\mathbb{R}^d$, the geometric median is defined, following \citet{haldane1948note}, as
\begin{equation}
m = \operatorname*{argmin}_{h\in\mathbb{R}^d}
\mathbb{E}\big[\|X-h\|-\|X\|\big],
\end{equation}
where $\|\cdot\|$ denotes the Euclidean norm. The inclusion of the centering term $-\|X\|$ in the expectation ensures that the objective function is well-defined, even in the absence of a first-order moment for $X$. Provided that the distribution of $X$ is not concentrated on an affine line, the geometric median exists and is unique \citep{kemperman1987median}. Furthermore, when the distribution of $X$ is symmetric around its mean $\mu$, then $m = \mu$. Unlike the empirical mean, the geometric median generally does not admit a closed-form expression. Its main appeal, however, lies in its robustness: in contrast to the sample mean, it has a bounded influence function and a breakdown point equal to $0.5$. This lack of an analytical solution has motivated the development of several numerical procedures for its computation. A classical iterative method is Weiszfeld's algorithm \citep{weiszfeld1937point,vardi2000multivariate}. As a complementary approach, \citet{cardot2013efficient} introduced an averaged stochastic gradient algorithm (ASGD), which provides an online alternative for 
estimating the geometric median. In this algorithm, the averaging operation accelerates convergence by smoothing the oscillations of the successive estimates around the target parameter.
The $L_p$ and almost sure rates of convergence for the resulting averaged estimator $\overline{m}_n$ are provided in \citet{godichon2016estimating}, and, under suitable assumptions, its asymptotic efficiency is established in \citet{cardot2013efficient}.

\paragraph{Framework and objectives.}
We consider the estimation of the geometric median when some coordinates of
$X$ are missing. Let $S\subset\{1,\ldots,d\}$ denote the random set of
observed coordinates and let $P_S$ be the associated orthogonal projection.
The available observation is therefore $Y=P_SX$. Adopting the classical framework of missing-data mechanisms introduced by \cite{rubin1976inference},
missingness may be classified as missing completely at random (MCAR), missing
at random (MAR), or missing not at random (MNAR); see also
\cite{little2019statistical}. In our setting, the missingness mechanism can
affect the distribution of the observed projections $P_SX$ and may therefore
alter the identifiability of the geometric median. In particular, the
non-concentration assumption that guarantees existence and uniqueness in the
complete-data setting may no longer hold after projection onto the observed
coordinates. Our objective is to develop robust stochastic approximation
procedures for estimating the geometric median from partially observed data,
without imputing the missing
coordinates.

\paragraph{Some related work.}
A common strategy for handling missing entries is to impute the unobserved
components before applying stochastic gradient methods. However, as noted by Jones~\citep{jones1996indicator}, imputation may induce a bias in the resulting gradient. This has motivated the development of stochastic optimization
methods that explicitly account for missing observations. For instance, \cite{ayme2023naive,ayme2024random} investigate SGD with zero-imputed data and study the impact of the resulting imputation bias. In the context of parameter
estimation, \cite{loh2011high} characterize the bias induced by zero imputation under MCAR and derive corresponding estimation guarantees, while \cite{ma2017stochastic} develop stochastic gradient methods tailored to
large-scale problems with missing entries. More recently, \cite{sportisse2020debiasing} show that averaged debiased SGD achieves optimal one-pass rates for linear regression. Our approach differs fundamentally from these imputation-based methods. We construct the stochastic gradient directly from the observed coordinates, without imputing the missing entries. As a consequence, the stochastic gradient is unbiased for the gradient of the criterion induced by the observed data, and no correction for imputation bias is required. This framework enables the direct derivation of consistency and convergence rates. 

\paragraph{Contributions.} 
This work offers three main contributions. First, we formulate a
stochastic approximation framework for geometric median estimation with
missing data that operates directly on the observed coordinates and therefore
avoids the bias associated with imputation-based procedures. We identify sufficient conditions ensuring the existence and uniqueness, even in the missing data case. Second, we establish non-asymptotic convergence guarantees for both the recursive and averaged stochastic approximation algorithms. In particular,
we derive explicit $L^2$ bounds for the recursive estimator and show that Polyak--Ruppert averaging improves the convergence rate to the parametric order in quadratic mean. Our analysis also provides higher-order moment bounds required to control the nonlinear remainder terms. Third, we establish the asymptotic normality of the averaged estimator and identify its asymptotic covariance matrix explicitly. The covariance structure reflects the observation pattern through the projected data, highlighting the effect of missingness on the statistical efficiency of the estimator. These core contributions provide a unified stochastic approximation analysis of geometric median estimation under general missing-data patterns.

\paragraph{Outline.} 
The paper is organized as follows. Section~\ref{sec:general_framework} introduces the complete and missing data settings, defines the corresponding objective functions, and states the assumptions used throughout the paper. We then establish the existence and uniqueness of the geometric median under missing observations. Section~\ref{sec:consistency} presents the stochastic approximation algorithms and establishes their almost sure consistency. Section~\ref{sec:convergenceraterec} derives non-asymptotic convergence rates for the recursive estimator, including a second-moment bound, with explicit constants. Section~\ref{sec:convergence_rate_averaged} studies the averaged estimator and
establishes its $L^2$ convergence rates. In Section~\ref{sec:conv_rate_complete_data_case}, we recall the convergence rates obtained for the stochastic approximation procedure
in the complete-data case; these results provide the baseline for our
theoretical analysis. Sections~\ref{sec:simulations} and~\ref{sec:empirevalrealdata} present a numerical study based on simulated data and the Melbourne dataset, which contains information on residential properties in Melbourne, Australia. These studies illustrate the numerical behavior and finite-sample performance of the proposed approach. Proofs are postponed in Appendix.

\section{General framework}\label{sec:general_framework}

In this section, we introduce the general framework underlying our work. After recalling the complete schema data case, we first describe the observation scheme and the associated notation, before defining the objective function in the missing schema data case and stating the assumptions required for the subsequent theoretical results. This framework will serve as the basis for establishing the existence and uniqueness of the minimizer in the presence of missing observations.

\subsection{Complete data case}\label{subsec:complete_data_case}

Let $X$ be a continuous random vector taking values in $\mathbb{R}^d$. The geometric median is defined as the minimizer $m \in \mathbb{R}^d$ of the function $G$ defined by:
\[
G(h) := \mathbb{E}\big[\|X - h\| - \|X\|\big].
\]

In the absence of missing data, \cite{kemperman1987median} established the uniqueness of the geometric median under the following assumption.

\begin{assumption}

\label{assumption1}
The random vector $X$ is not supported on a straight line: for all $h \in \mathbb{R}^d$, there exists $h' \in \mathbb{R}^d$ such that
\[
\langle h, h' \rangle = 0
\quad \text{and} \quad
\operatorname{Var}\big(\langle X, h' \rangle\big) > 0.
\]
\noindent
Indeed, strict convexity can be lost when $X$ is supported on an affine line, since $G$ may then be constant along a segment of that line; this is precisely the case that Assumption~\ref{assumption1} is intended to exclude. This strict convexity ensures the uniqueness of the minimizer of ${G}$. Notice also that its gradient is bounded, since $ \|\nabla G(h)\| = \|\mathbb{E}   [ \frac{(X - h) }{\|X - h\|} ]  \|    \le 1$ whenever it exists. This boundedness yields a bounded influence function and thus confers robustness against outliers and heavy-tailed distributions (see \cite{kemperman1987median}). Moreover, consistency of the empirical geometric median does not require the existence of the Hessian of $G$: Assumption~\ref{assumption1} is sufficient (see 
\cite{kemperman1987median}).
\end{assumption}
\subsection{Missing data case}\label{subsec:missing_data_case}

\paragraph{Random vector with missing data.}
We consider a random vector $X \in \mathbb{R}^d$ with possibly missing components. Let $S \subset \{1,\dots,d\}$ denote the random set of observed indices, and let $M$ denote the set of all possible missingness patterns. We write $s$ for a realization of $S$, and $Y$ for the corresponding observed vector. For each pattern $S$, we define the diagonal matrix $P_S \in \mathbb{R}^{d \times d}$ associated with the observed components, whose diagonal entries are given by
$(P_S)_{ii} = \mathbf{1}_{\{ i \in S \}}, \text{ } i = 1,\dots,d$, extradiagonal terms being zero. The matrix $P_S$ thus projects any vector onto its observed coordinates by retaining observed entries and setting the missing ones to zero. The observed vector is then written as: $Y = P_S X$. This formulation allows us to cover the usual missing data mechanisms, classified as MCAR, MAR or MNAR -(see~\cite{rubin1976inference}). In our framework, these mechanisms describe the dependence between the observation pattern $S$ and the complete vector $X$, whereas Assumption~\ref{assumption1} concerns the distribution of the observed vector $Y=P_SX$. Under MCAR, the distribution of $Y$ inherits the relevant structural properties of $X$, whereas under MAR or MNAR these properties may be altered by the dependence between $S$ and $X$. This motivates formulating Assumption~~\ref{assumption1} directly in terms of the projected observations $P_SX$, without restricting our analysis to a particular missingness mechanism.

\paragraph{Objective function under missing data.}
In the presence of missing data, the geometric median is estimated by minimizing an adapted function.
We denote by $\tilde{m}$, whenever it exists, a minimizer of the functional $\tilde{G}$ defined by:
\begin{equation}
\tilde{G}(h) 
:= \mathbb{E} \left[ \| P_S (X - h) \| \right],
\qquad h \in \mathbb{R}^d.
\label{eq:Gtildedef}    
\end{equation}
We also introduce the conditional version corresponding to a realization $s$ of $S$,
\begin{equation}
    \tilde{G}_s(h) = \mathbb{E} \left[ \| P_S (X - h) \| \mid S = s \right] .
    \label{eq:Gtildes}
    \end{equation}
For $h\in\mathbb R^d$, the gradient of $\tilde G$
is given by
\[
\nabla\tilde G(h)
=
-\,\mathbb E\!\left[
\frac{P_S(X-h)}{\|P_S(X-h)\|}
\right],
\]
and the gradient remains bounded, since
\[
\left\|
\frac{P_S(X-h)}{\|P_S(X-h)\|}
\right\|
\le
1
\qquad\text{a.s.}
\]
This boundedness ensures that the geometric median retains its
robustness properties even in the presence of missing data: the influence of
outlying observations is bounded uniformly, and the recursive procedure
remains stable even when the observed projections are contaminated.
The following assumptions will be used throughout the paper.

\begin{assumption}[symmetry]\label{assumption2}
The random variable $P_{S}X$ is symmetric:
\[
P_S(X-m)\stackrel{d}{=}-P_S(X-m)
\]
\end{assumption}
Assumption~\ref{assumption2} is a symmetry condition ensuring that $m$ is a minimizer of $\tilde{G}$ (see~\ref{subsec:existence_uniqueness_missing}). Proposition~\ref{prop:symmetry-missing} provides a necessary condition for this assumption to hold. Note that, even in the absence of this assumption, the minimizer $\tilde{m}$ of $\tilde{G}$ still exists and can be interpreted as the geometric median of $X$ in the presence of missing data. 

\paragraph{Assumption~\ref{assumption2}, MCAR, MAR and MNAR.}
Under the MCAR (Missing Completely At Random) mechanism, Assumption~\ref{assumption2} is automatically satisfied, since the missingness pattern is independent of the data and therefore preserves the symmetry of the distribution. In contrast, under MAR (Missing At Random) and MNAR (Missing Not At Random) mechanisms, Assumption~1 may fail. In particular, under a MAR setting, the missingness mechanism can depend on the observed values and may destroy symmetry. For example, consider the following MAR mechanism. Let $X = (X_1,\dots,X_d)$. The coordinates are observed sequentially until the first index $j$ such that $X_j > 0$. All subsequent coordinates $\{j+1,\dots,d\}$ are then unobserved. This missingness mechanism depends on the observed data and induces an asymmetric truncation of the distribution. As a consequence, even if the original vector $X$ is symmetrically distributed, the distribution of the observed projected vector is no longer symmetric. Hence, Assumption~1 is not satisfied in general under such MAR (and, \emph{a fortiori}, MNAR) mechanisms. Consider now the following mechanism.  For each coordinate $X_i$ such that $X_i \ge 0$, multiply $X_i$ by $-1$ with probability $1/2$, independently of the other coordinates. If the original distribution of $X$ is symmetric about $0$, this random sign transformation preserves symmetry.  The link between the types of missing datas are summarized in the table below. The relationship between the different missing data mechanisms and Assumption~1 is summarized in Table~\ref{tab:missingdataassumption1}.
\begin{table}[h!]
\centering
\begin{tabular}{|l|c|}
\hline
\textbf{Missingness mechanism} & \textbf{Assumption~\ref{assumption2}} \\
\hline
MCAR (Missing Completely At Random) & Always satisfied \\
MAR (Missing At Random) & Not always satisfied \\
MNAR (Missing Not At Random) & Not always satisfied \\
\hline
\end{tabular}
\caption{Validity of Assumption~\ref{assumption2} under different missing data mechanisms}
\label{tab:missingdataassumption1}
\end{table}

\begin{assumption}{(covering condition)}\label{assumption3}
There exist $k \in \mathbb{N}^*$ subsets $s_1^*, \ldots, s_k^* \subset \{1,\ldots,d\}$ such that
\[
\{1,\ldots,d\}=\bigcup_{j=1}^k s_j^*,
\]
and, for each $j=1,\ldots,k$,
\begin{enumerate}
    \item $\mathbb{P}\left[S =  s_j^*\right]>0$;
    \item the projected random vector $P_{s_j^*}X$ is not supported on a straight line.
\end{enumerate}
\end{assumption}
\noindent
Assumption~3 is a covering condition that guarantees the uniqueness of the
minimizer (see Section~\ref{subsec:existence_uniqueness_missing}) by preventing
degenerate observation schemes that would lead to non-identifiability of some
coordinates, and it also ensures the consistency of the estimation algorithm
(see Section~\ref{sec:consistency}).
This assumption holds, for instance, when $\mathbb{P}[ S = \lbrace 1 , \ldots , d \rbrace ] >0$ and if $X$ is not concentrated on a straight line.  In the Gaussian case with positive variance, this assumption is satisfied as soon as $\# s_{j}^{*} \geq 2$.
On the other hand, Assumption~3 may fail. For instance,
let $d=2$, $X=(X_1,X_2)$ with independent standard Gaussian components
$X_1,X_2\sim\mathcal{N}(0,1)$, and $\mathbb{P}[S=\{1\}]=1$. In this case,
only the first component of $X$ is observed. Hence, any subset $s_j^*$
satisfying \(\mathbb{P}[S=s_j^*]>0\) must equal $\{1\}$, so that
$\bigcup_{j=1}^{k}s_j^*=\{1\}\neq\{1,2\}$. Thus, the covering condition is
violated and the second coordinate of the mean vector cannot be identified.
\begin{assumption}[Inverse moments conditions]\label{assumption4}
Let $s_1^*,\dots,s_k^*$ be the subsets defined in Assumption~3. There exists a finite constant $C_a^*$ ($a \in \{1,2\}$ ) such that, for every $h\in \mathbb{R}^d$ :
\[
\mathbb{E}\!\left[ \|P_{s_j^*}(X - h)\|^{-a} \right] \le C_a^*,
\qquad j = 1,\dots,k.
\]
\end{assumption}
\noindent
Assumption~4 provides the inverse moment conditions needed to control the stochastic gradients and is a key ingredient in establishing non asymptotic convergence rates of stochastic gradient estimates (see Theorem~\ref{thm:convergenceRateL2}). In the Gaussian setting, this assumption is satisfied whenever either $\mathbb{P}\left[S=\{1,\ldots,d\}\right]>0$ with $d\geq 3$, or $\#s_j^*\geq 3$ for all $j$. Nevertheless, this assumption may fail even for regular distributions. For instance, let $d=2$, let $X=(X_1,X_2)$ have independent Gaussian components $X_1,X_2\sim\mathcal{N}(0,1)$, and consider the observation pattern $S=\{1\}$. Then, for all $i\in\{1,\dots,d\},\quad \bigl(P_S(X-h)\bigr)_i=\mathbf{1}_{\{i\in S\}}\,(X_i-h_i).$ Since the Gaussian density is positive at zero, $\mathbb{E}\!\left[|X_1-h_1|^{-1}\right]=+\infty,$
so Assumption~4 is not satisfied for $a=1$.

\begin{assumption}[Local Non-Degeneracy]\label{assumption5}
There is a positive constant $\tilde{C}_a > 0$ ($a \in \{1,2\}$ )  such that for all $s \in M$ with $\mathbb{P} \left[ S = s \right] > 0$, and for all $h \in \mathbb{R}^d$:
\[
\mathbb{E}\!\left[ \|P_{s}(X - h)\|^{-a} \right] \le \tilde{C}_a
\]
\end{assumption}

\noindent 
Assumption~5 ensures that the functional $\tilde{G}$ is twice differentiable and plays a key role in establishing the convergence rate of the averaged algorithm (see Theorem~\ref{thm:convergenceL2averaged}). Note that Assumption~4 bounds the inverse moments only for the specific covering subsets $s_j^*$ and is primarily used to prove the positive definiteness of the theoretically aggregated operator. In contrast, Assumption~5 requires this bound to hold for \textit{all} observation patterns $s$ with positive probability, which is necessary to control the stochastic noise and establish the convergence rate of the averaged algorithm.

\subsection{Existence and uniqueness of the median with missing data}\label{subsec:existence_uniqueness_missing}
We investigate the convexity of $\tilde{G}$ in the presence of missing observations. We first establish the strict convexity of $\tilde{G}_s$ for $s$ satisfying Assumption~3. Then, using the covering condition in Assumption~3, we extend this property to the entire parameter space, which allows us to prove the uniqueness of the minimizer of $\tilde{G}$, and that $\tilde{m} = m$. The following lemma is the key ingredient in establishing the strict convexity of the objective function. It shows that, under the symmetry condition, $\tilde{G}_{s_j^*}$ is strictly convex on the corresponding observation space.

\begin{lemma}\label{lemma:strictconvexityGsl}
Let $s_j^*$ be defined as in Assumption~3. Under Assumption~2, the functional
$\tilde{G}_{s_j^*}$ is strictly convex on
$\operatorname{Im}(P_{s_j^*})$.
\end{lemma}

The next lemma shows that the strict convexity of $\tilde{G}_{s_j^*}$ implies the strict convexity of the objective function: $\tilde{G}$. The covering condition in Assumption~3 ensures that every non-zero direction in $\mathbb{R}^d$ is observed by at least one projection.

\begin{lemma}\label{lemma:strictconvexityG}
Under Assumptions~2 and~3, $\tilde{G}$ is strictly convex on $\mathbb{R}^d$.
\end{lemma}
\noindent
As a direct consequence of lemma~\ref{lemma:strictconvexityG}, the minimizer of $\tilde{G}$ is uniquely defined.

\begin{corol}\label{corol:uniquemedian}
Under Assumptions~2 and~3, the following assertions hold:

\begin{enumerate}
    \item for every $h\in\mathbb R^d\setminus\{m\}$,
\[
\langle \nabla\tilde G(h),h-m\rangle>0 .
\]
\item $\tilde{m}$ is the unique minimizer of $\tilde{G}$
\end{enumerate}

\end{corol}

\section{The algorithms}\label{sec:consistency}

In this section, we study the consistency of the stochastic approximation procedure used to estimate the geometric median. We first recall the averaged stochastic gradient algorithm (see \cite{cardot2013efficient}) in the full observation setting, where all the coordinates of the observations are available. This provides the reference framework and highlights the role of the stochastic gradient and the averaging procedure. We then extend this approach to the missing data setting by incorporating the available observations through the corresponding projection operators. The consistency analysis of the resulting recursive estimator relies on the properties of the associated population criterion and the assumptions introduced in the previous sections.

\subsection{Estimation algorithm in the full observation setting}\label{subsec:estimation_full_obs_setting}

We first recall the stochastic approximation procedure for estimating the geometric median in the standard setting where the observations are fully available. A classical approach is based on an averaged stochastic gradient algorithm; see, e.g., \cite{robbins1951stochastic, ruppert1988efficient, cardot2013efficient, godichon2016estimating}. Let $X_1,\ldots,X_n,\ldots$ be independent and identically distributed copies of $X$, observed sequentially. The recursive procedure is defined, for all $n\geq0$, by
\begin{align}
m_{n+1}
&=
m_n+\gamma_{n+1}
\frac{X_{n+1}-m_n}{\|X_{n+1}-m_n\|},
\label{mediangeometric}\\
\overline{m}_{n+1}
&=
\overline{m}_n-\frac{1}{n+2}
\left(m_{n+1}-\overline{m}_n\right),
\label{mediangeometricmean}
\end{align}
where $m_0=\overline{m}_0$ is chosen arbitrarily. The stochastic gradient appearing in \eqref{mediangeometric} is uniformly bounded, which provides robustness with respect to outlying observations. The Polyak--Ruppert averaging step in \eqref{mediangeometricmean} improves the convergence properties of the stochastic approximation sequence by reducing its fluctuations. Non-asymptotic $L^p$ and almost sure convergence rates for $\overline{m}_n$ have been established in \cite{godichon2016estimating}, while asymptotic efficiency has been studied in \cite{cardot2013efficient} under additional assumptions.

\subsection{Estimation algorithm and asymptotic results under missing data}

We now consider the estimation of the geometric median in the presence of missing observations. The stochastic approximation procedure is constructed by replacing the full gradient by an unbiased estimator based on the observed components. Let $(P_{S_1}X_1,S_1),\ldots,(P_{S_n}X_n,S_n)$ be independent and identically distributed copies of $(P_SX,S)$. For each observation pattern $S_i$, the matrix $P_{S_i}$ denotes the diagonal projection matrix whose $j$-th diagonal entry is equal to one if the $j$-th coordinate is observed and zero otherwise.
\newline
The recursive algorithm is defined, for $n\geq0$, by
\begin{align}
m_{n+1}
&=
m_n+\gamma_{n+1}
\frac{P_{S_{n+1}}(X_{n+1}-m_n)}
{\|P_{S_{n+1}}(X_{n+1}-m_n)\|},
\label{missingmedian}
\\
\overline m_{n+1}
&=
\overline m_n+\frac{1}{n+2}
(m_{n+1}-\overline m_n),
\label{missingmedianaverage}
\end{align}
where $m_0=\overline m_0$ is chosen arbitrarily. The step size parameter satisfies:
\[
\sum_{n\geq0}\gamma_n=+\infty,
\qquad 
\sum_{n\geq0}\gamma_n^2<+\infty .
\]
The strict convexity established by Corollary~\ref{corol:uniquemedian}, provide the key property required for the convergence analysis.
\begin{thm}\label{thm:consistency}
Under Assumptions~1--3,
\[
m_n\xrightarrow[n \to \infty]{\text{a.s}} m
\]
\end{thm}

\section{Convergence rates of the stochastic gradient algorithm}\label{sec:convergenceraterec}

In this section, we establish the convergence rate of the stochastic
approximation procedure in the presence of missing data. The regularity
condition required to control the singular terms arising from the
projections $P_SX$ was introduced by Assumption~4 in Section~2.
Our analysis follows the same strategy as in the complete-data case,
with the gradient replaced by an operator that aggregates the
contributions of the different observation patterns. A distinctive
feature of the missing-data setting is that the Hessian associated
with a single observation pattern does not even exist.

\paragraph{Introduction of two operators.}
We now introduce a surrogate for the gradient and its associated Jacobian matrix, constructed by aggregating the conditional contributions. For $h\in\mathbb{R}^d$, $k$ and $s_j^*$ as in~\ref{assumption3} define:
\[
\operatorname{D}\widetilde{G}^*(h)
=
\sum_{j=1}^k
\mathbb{P}\left[S=s_j^*\right]\,
\nabla\widetilde{G}_{s_j^*}(h).
\]
This operator represents the average contribution of the different
observation patterns to the gradient of $\tilde{G}$. In contrast to the
complete-data setting, each term
$\nabla\widetilde{G}_{s_j^*}$ only contains information from the corresponding
observed subspace. We also introduce the associated Jacobian matrix
\[
\mathcal{J}^*(h)
:=
\nabla\operatorname{D}\widetilde{G}^*(h)
=
\sum_{j=1}^k
\mathbb{P}\left[S=s_j^*\right]\,
\nabla^2\widetilde{G}_{s_j^*}(h).
\]
The role of $\mathcal{J}^*(h)$ is analogous to that of the Hessian of the
objective function in the complete-data setting. Although the Hessian
associated with a single observation pattern may fail to be positive definite
on the whole space, the aggregation over the different observation patterns
restores the required non-degeneracy. The following lemma, whose proof is
deferred to the Appendix, establishes the positive definiteness of
$\mathcal{J}^*(h)$. This property will be used throughout the convergence
analysis.

\begin{lemma}\label{lemma:defpos}
Suppose assumption~\ref{assumption4} or assumption~\ref{assumption5} holds. Then, for every $h\in\mathbb{R}^d$, the matrix $\mathcal{J}^*(h)$ is symmetric
positive definite and we denote $\lambda_{\min}^{*} := \lambda_{\min} \left( \mathcal{J}^{*}(m) \right)$.
\end{lemma}

To derive the quadratic mean rate of convergence, we first establish a preliminary, possibly suboptimal, bound on the fourth-order moment.
\begin{prop}[Fourth-moment convergence rate]\label{prop:convergenceRateL4}
Let $\gamma_n=c_\gamma n^{-\alpha}$ with $\alpha\in(1/2,1)$, and let
$\beta>0$ and $p\ge 2$ satisfy
\begin{equation}\label{propbeta}
\alpha+\beta<1, \qquad 2 \alpha - 2\beta > 1 \qquad \alpha + \beta (2 p - 4) > 1 \qquad  \beta(2p-3)\ge 2\alpha.
\end{equation}
Then, under Assumptions~\ref{assumption1}--~\ref{assumption4}, for all $n>0$, there exists a constant
$C^*>0$, given by~\eqref{eq:Cstar}, such that
\[
\mathbb E\!\left[\|m_n-m\|^4\right] \le \frac{C^*}{(n+1)^{\,2\alpha-2\beta}}.
\]
\end{prop}

The preceding fourth-moment estimate provides the control of the remainder
term in the second-moment recursion. We can therefore derive the following
second-moment convergence rate.
\begin{thm}[Rate of convergence in quadratic mean]\label{thm:convergenceRateL2}
Under the assumptions~\ref{assumption1}--~\ref{assumption4}, there exists a constant $C^{**}>0$, given
by~\eqref{eq:Cstarstar}, such that for all $n\ge 0$,
\[
\mathbb E\!\left[\|m_n-m\|^2\right]
\le
\frac{C^{**}}{(n+1)^{\alpha}}.
\]
More explicitly, for \(n\ge3\),
\[
\begin{aligned}
\mathbb E\!\left[\|m_n-m\|^2\right]
&\le
\exp\!\left(
-\frac{\lambda_{\min}^* c_\gamma}{4}
\Bigl[n^{1-\alpha}-(n_0+1)^{1-\alpha}\Bigr]
\right)
\left(
\frac{3\alpha-2\beta}{3\alpha-2\beta-1}
\frac{c_\gamma36C_{2}^{*2} C^*}{\lambda_{\min}^*}
+
c_\gamma^2\frac{2\alpha}{2\alpha-1}
+
K_2
\right)
\\
&\quad
+
 \frac{1}{\lambda_{\min}^*} 
\left(
\frac{36C_{2}^{*2}C^*2^{2\alpha-2\beta}}{\lambda_{\min}^*(n+1)^{2\alpha - 2\beta}}
+
\frac{2^\alpha c_\gamma}{(n+1)^{\alpha}}
\right),
\end{aligned}
\]
where $n_{0} = \max \left\{ \left\lceil (\lambda^*_{\min} c_\gamma)^{1/\alpha} - 1 \right\rceil,\, 0 \right\}$, and   $K_2$ is given   by~\eqref{eq:Kp}.

\end{thm}
\begin{remark}
We recover the standard convergence rates of stochastic
optimization in the complete-data setting, namely,
an exponentially decreasing initialization error and
a leading term of order
$\lambda_{\min}^{*-1}(n+1)^{-\alpha}$
\citep{gadat2017optimal,moulines2011non}.
An additional asymptotically negligible term of order
$(n+1)^{2\beta-2\alpha}$ also appears.
This term arises from the fact that the objective function
is only locally strongly convex and accounts for the
remainder error induced by the linearization of the gradient
\citep{godichon2019p}.
\end{remark}
\begin{remark}
Obviously, the convergence depends on the missingness mechanism. Indeed, $\lambda_{\min}^{*}$ depends on $\mathbb{P}[S=s_j^*]$, so its variation may be related to that of $\mathbb{P}[S=s_j^*]$. In particular, $\lambda_{\min}^{*}$ may vary in the same direction as $\mathbb{P}[S=s_j^*]$. In particular, all else being equal, a decrease in $\lambda_{\min}^{*}$, which is associated with a lower probability of observing a pattern satisfying Assumption~\ref{assumption3}, tends to increase the constants in the bound, since \(\lambda_{\min}^{*}\) appears in their denominators.
\end{remark}

\begin{remark}
Observe that, under the additional Assumption \ref{assumption5}, the functional $\tilde{G}$ is twice continuously differentiable, and its Hessian at $m$ is positive definite. Let $\tilde{\lambda}_{\min}$ denote the smallest eigenvalue of $\nabla^2 \tilde{G}(m)$ and set $\tilde{L}=6\tilde{C}_2$. Then, the conclusions of proposition~\ref{prop:convergenceRateL4} theorem~\ref{thm:convergenceRateL2} remain valid upon replacing $\lambda_{\min}^{*}$ and $L_{*}$ with $\tilde{\lambda}_{\min}$ and $\tilde{L}$,  respectively. With these replacements, the constants $C^*$ and $C^{**}$ are then denoted: $\widetilde{C}^*$ and $\widetilde{C}^{**}$.   
\end{remark}

\begin{corol}\label{corol:thmconvrateL2}
Under the assumptions~\ref{assumption1}--~\ref{assumption5}, there exist constants $\widetilde C^{*}>0$ and $\widetilde C^{**}>0$, such that for all $n\ge 0$,
\[
\mathbb E\!\left[\|m_n-m\|^2\right]
\le
\frac{\widetilde C^{**}}{(n+1)^{\alpha}}.
\]
More explicitly, for \(n\ge3\),
\[
\begin{aligned}
\mathbb E\!\left[\|m_n-m\|^2\right]
&\le
\exp\!\left(
-\frac{\widetilde{\lambda}_{\min} c_\gamma}{4}
\Bigl[n^{1-\alpha}-(n_0+1)^{1-\alpha}\Bigr]
\right)
\left(
\frac{3\alpha-2\beta}{3\alpha-2\beta-1}
\frac{c_\gamma36 \widetilde{C}_{2} \widetilde{C}^*}{\widetilde{\lambda}_{\min}}
+
c_\gamma^2\frac{2\alpha}{2\alpha-1}
+
K_2
\right)
\\
&\quad
+
 \frac{1}{\widetilde{\lambda}_{\min}} 
\left(
\frac{36\widetilde{C}_{2}^{2}\widetilde{C}^*2^{2\alpha-2\beta}}{\widetilde{\lambda}_{\min}(n+1)^{2\alpha - 2\beta}}
+
\frac{2^\alpha c_\gamma}{(n+1)^{\alpha}}
\right),
\end{aligned}
\]
where $n_{0} = \max \left\{ \left\lceil (\widetilde{\lambda}_{\min} c_\gamma)^{1/\alpha} - 1 \right\rceil,\, 0 \right\}$, and   $K_2$ is given   by~\eqref{eq:Kp}.
    
\end{corol}

\section{Convergence rate of the averaged estimator}\label{sec:convergence_rate_averaged}

We now focus on the convergence of the averaged estimators. More specifically, we investigate their mean-square convergence rates and establish their asymptotic normality. The following theorem provides bounds on their mean-square error.

\begin{thm}[Convergence rate of the averaged estimator]
\label{thm:convergenceL2averaged}
Under Assumptions~\ref{assumption1}--~\ref{assumption5},   for all $n\ge0$, one has
\begin{align*}
 \sqrt{\mathbb{E} \left[ \| \overline{m}_n - m\|^2 \right] }& \le \frac{1}{\sqrt{(n + 1)}}\text{Tr}\left( \tilde{H}^{-1}\tilde{\Sigma}(m)\tilde{H}^{-1} \right) + \frac{1}{(n+1)^{1+\alpha/4}}\frac{8\tilde{C}_{2}\sqrt{C^{**}}}{(2-\alpha)\tilde{\lambda}_{\min}^{2}} \\
& + \frac{6\sqrt{C^*}\tilde{C}_{2}}{\widetilde{\lambda}_{\min}(1-\alpha+\beta)}
\frac{1}{(n+1)^{\alpha-\beta}} + \frac{1}{c_{\gamma}(n+1)^{1-\alpha/2}}\left(
3\sqrt{C^{**}}  +  \sqrt{\mathbb{E}\left[\|m_0 - m\|^2 \right]}  \right)
\end{align*}
\end{thm}
We thus obtain a convergence bound whose leading term is the trace term scaled by $1/\sqrt{n}$, in line with \citep{gadat2017optimal}. The remainder consists of a contribution of order $n^{-(\alpha-\beta)}$ arising from the linearization error of the gradient, together with standard higher-order terms of order $n^{-(1-\alpha/2)}$
\citep{cardot2017online,pelletier2000asymptotic}.

Finally, the following theorem establishes the asymptotic normality of our estimators.

\begin{thm}
Under Assumptions~1--5,
\[
\sqrt{n}\,(\overline{m}_n-m) \;\xrightarrow{d}\;
\mathcal{N}\!\left( 0,\, \tilde H^{-1}\tilde\Sigma(m)\tilde H^{-1} \right),
\]
where
\[
\tilde H:=\nabla^2\tilde G(m) \quad \quad \text{and} \quad \quad 
 \tilde\Sigma (m)
:=
\mathbb{E}\!\left[
\frac{
P_S(X-m)\bigl(P_S(X-m)\bigr)^\top
}{
\|P_S(X-m)\|^2
}
\right].
\]
\end{thm}
The proof follows the same line as this of Theorem 3.2 in~\cite{godichon2019online} and is not given. The difference from the complete-data setting lies in the asymptotic covariance matrix. In that setting, it is given by $H^{-1}\Sigma H^{-1}$ \citep{cardot2013efficient},
where $H$ is the Hessian of the objective function $G$ defined in \eqref{def::G}, and $\Sigma$ is the covariance matrix of its stochastic gradient, both evaluated at the median. These matrices are given in \eqref{def::HessG} and \eqref{def::varG}, respectively. 

\begin{remark}
All the preceding results on mean-square convergence rates and asymptotic normality remain valid without Assumption~\ref{assumption2}, provided that $m$ is replaced by $\tilde{m}$.
    \end{remark}
\section{Convergence rates in the complete-data case}\label{sec:conv_rate_complete_data_case}
It is worth noting that, in the complete-data setting, mean squared convergence rates were established in \cite{cardot2017online}, although without explicit constants. Here, we provide an alternative to their result, with fully explicit constants.
More precisely, suppose that assumption~\ref{assumption1} holds, and that for
$a \in \{1,2\}$, there exists a positive constant $C_a$ such that, for all $h \in \mathbb{R}^d$,
\begin{equation}\label{ass::complete}
    \mathbb{E}\left[ \frac{1}{\|X-h\|^a}     \right] \leq C_a.
\end{equation}
Under these assumptions, the functional
\begin{equation}\label{def::G}
    G : h \longmapsto     \mathbb{E}\left[\|X-h\|-\|X\|\right]
\end{equation}
is twice continuously differentiable, and its Hessian at the geometric median $m$ is positive definite. Let $\lambda_{\min}$ denote the smallest eigenvalue of this Hessian where
\begin{equation}\label{def::HessG}
\nabla^{2}G(m) = \mathbb{E} \left[ \frac{1}{\| X - m \|} \left( I_{d} - \frac{(X-m)(X-m)^{T}}{\left\| X-m \right\|^{2}} \right) \right]
\end{equation}

Then we obtain the following mean squared error bounds for the geometric median estimators in the complete-data case.
\begin{thm}[Rate of convergence in quadratic mean in complete case]\label{thm:convergenceRateL2complete}
Suppose that $X$ is not concentrated on a straight line and that equation \eqref{ass::complete} is fulfilled. Let $\alpha$ and $\beta$ satisfy the inequalities in~\eqref{propbeta}, which imply, in particular, that $2\alpha-2\beta>1$. Then, for all $n\geq 3$,
\[
\begin{aligned}
\mathbb E\!\left[\|m_n-m\|^2\right]
&\le
\exp\!\left(
-\frac{\lambda_{\min}  c_\gamma}{4}
\Bigl[n^{1-\alpha}-(n_0+1)^{1-\alpha}\Bigr]
\right)
\left(
\frac{3\alpha-2\beta}{3\alpha-2\beta-1}
\frac{c_\gamma 36C_{2}^{2} C^*}{\lambda_{\min} }
+
c_\gamma^2\frac{2\alpha}{2\alpha-1}
+
K_2
\right)
\\
&\quad
+
\left(\frac{1}{\lambda_{\min}}+c_\gamma\right)
\left(
\frac{36C_{2}^{2} C^*2^{2\alpha-2\beta}}{\lambda_{\min}(n+1)^{2\alpha - 2\beta}}
+
\frac{2^\alpha c_\gamma}{(n+1)^{\alpha}}
\right),
\end{aligned}
\]
where $n_{0} = \max \left\{ \left\lceil (\lambda_{\min} c_\gamma)^{1/\alpha} - 1 \right\rceil,\, 0 \right\}.$  and $K_2$ is given   by~\eqref{eq:Kp}.
\end{thm}

As for the non-averaged stochastic gradient estimators, \cite{cardot2017online} establish mean squared convergence rates for the averaged estimators in the complete-data setting. However, the constants in these bounds are again left unspecified. We hereby provide a convergence bound for the averaged estimators with explicit constants.

\begin{thm}[Convergence rate of the averaged estimator]
Under assumptions~\ref{assumption2}--~\ref{assumption5}, and  let $\alpha$ and $\beta$ satisfy the inequalities in~\eqref{propbeta}. Then, for all $n \geq 1$,
\begin{align*}
 \sqrt{\mathbb{E} \left[ \| \overline{m}_n - m\|^2 \right] }& \le \frac{1}{\sqrt{(n + 1)}}\text{Tr}\left( {H}^{-1} {\Sigma}  {H}^{-1} \right) + \frac{1}{(n+1)^{1+\alpha/4}}\frac{8 {C}_{2}\sqrt{C^{**}}}{(2-\alpha) {\lambda}_{\min}^{2}} \\
& + \frac{6\sqrt{C^*} {C}_{2}}{ {\lambda}_{\min}(1-\alpha+\beta)}
\frac{1}{(n+1)^{\alpha-\beta}} + \frac{1}{c_{\gamma}(n+1)^{1-\alpha/2}}\left(
3\sqrt{C^{**}}  +  \sqrt{\mathbb{E}\left[\|m_0 - m\|^2 \right]}  \right)
\end{align*}
where $H = \nabla^{2}G(m)$ and
\begin{equation}\label{def::varG}
\Sigma := \mathbb{E} \left[ \frac{(X-m)(X-m)^{T}}{\left\| X-m \right\|^{2}} \right]
\end{equation}
is the variance of the gradient.
\end{thm}
The proofs of these theorems are not given since they are analogous to the ones of Theorems \ref{thm:convergenceRateL2} and \ref{thm:convergenceL2averaged}.

\section{Simulation study}\label{sec:simulations}

\subsection{Simulation design}
In what follows, we consider a Gaussian random vector

$$
X \sim \mathcal{N}(\mathbf{1},\Sigma)
$$
in $\mathbb{R}^{10}$, where $\mathbf{1}_{10}=(1,\ldots,1)^\top$ and $\Sigma$ is the Toeplitz covariance matrix with parameter $\rho=0.5$, that is,
$$
\Sigma_{i,j}=\rho^{|i-j|}, \qquad i,j\in\{1,\ldots,10\}.
$$
Throughout this section, we denote by $\pi$ the sigmoid function, defined by $\pi(x) := (1 + e^{-x})^{-1}$.

\paragraph*{Missing-data scenarios.}
We consider the three missing-data mechanisms. Let $S\subseteq{ \lbrace1,\ldots,10 \rbrace}$ denote the random set of observed coordinates.

\begin{itemize}
\item \textbf{MCAR.}
Each coordinate is independently missing with probability $p=0.3$, independently of $X$. In other words,
\[    \mathbb{P}[j\notin S\mid X]=p,
    \qquad j=1,\ldots,10.
   \]

\item \textbf{MAR.}
The first three coordinates of $X$ are always observed. For each $j\in\{4,\ldots,10\}$, the probability that the $j$th coordinate is missing depends only on the first three coordinates:
\[
\mathbb{P}[j\notin S\mid X]
=
\pi\left(\theta_j^\top (X[1:3]-m[1:3])^{\otimes 2}+\theta_{j,0}\right),
\]
where $X[1:3]=(X_1,X_2,X_3)^\top$, $\theta_j$ is drawn uniformly from $[-1,1]^3$, and $\theta_{j,0}$ is drawn uniformly from $[-1,1]$.

\item \textbf{MNAR.}
For each $j\in\{1,\ldots,10\}$, the probability that the $j$th coordinate is missing depends directly on its value:
\[
\mathbb{P}[j\notin S\mid X]
=
\pi\left(\theta_j (X[j]-m[j])^{2}+\theta_{j,0}\right),
\]
where $\theta_j$ and $\theta_{j,0}$ are independently drawn from the uniform distribution on $[-1,1]$.

\end{itemize}

By independence between $S$ and $X$, the MCAR scenario ensures that $P_{S}X$ is symmetric around $P_{S}m$. The following proposition ensures that, thank to their symmetric nature, MAR and MNAR scenario preserve this property as well.
 \begin{prop} 
\label{prop:symmetry-missing}
Let $X$ be an $\mathbb{R}^d$-valued random vector whose distribution is
symmetric about $m\in\mathbb{R}^d$.
 $S$.
Assume that, for every $s\subset\{1,\ldots,d\}$,
\begin{equation}
\label{eq:symmetric-mask}
\mathbb{P}\left[S=s\mid X=x \right]
=
\mathbb{P}\left[S=s\mid X=2m-x \right]
\end{equation}
for almost every $x\in\mathbb{R}^d$. Then, for every $s$ such that
$\mathbb{P}[S=s]>0$,
\[
P_sX-P_sm
\mid  S=s
\overset{\mathcal L}{=}
P_sm-P_sX
\mid  S=s .
\]
\end{prop}

\paragraph*{Contamination scenario.}
In addition to missingness, we introduce contamination by replacing a proportion

$$
\delta\in\{0,0.1,0.2,0.3\}
$$
of the observations (with possibly missing values) by the outlying vector $5 \cdot \mathbf{1}_{10}$.

\paragraph*{Comparison with other estimates.} 
Throughout the remainder of this section, we consider our averaged stochastic  gradient algorithm (GM) and compare it with two alternative approaches. 
The first, referred to as \emph{Naive}, consists in applying an averaged 
stochastic gradient algorithm using only observations with no missing 
components. The second, referred to as \emph{Coordinate}, consists in 
estimating the median of each coordinate separately through an online 
algorithm, using all available observations for each coordinate.

\subsection{Results}
\begin{figure}[h!]
\centering
\includegraphics[scale=0.55]{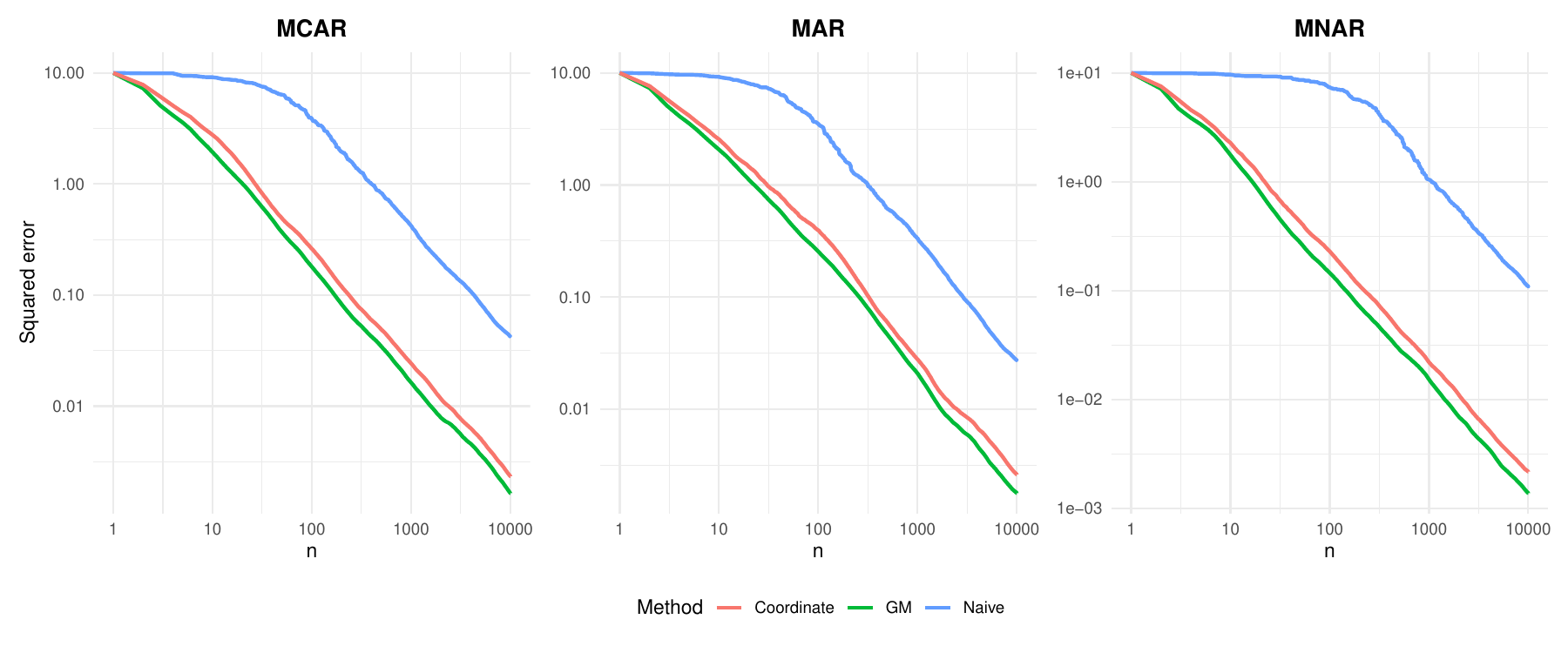}
\caption{Evolution of the quadratic error with respect to the sample size under the three missing-data scenarios: MCAR (left), MAR (center), and MNAR (right).}
\label{fig:evol}
\end{figure}

In Figure~\ref{fig:evol}, we focus on the evolution of the quadratic error with respect to the sample size under the different missing-data scenarios. We observe that both our method and the \emph{Coordinate} method continuously exploit the available information to improve their estimates as new observations are received. In contrast, the \emph{Naive} method can only update its estimate when a new fully observed vector is available. Consequently, its estimate remains unchanged over potentially long periods, which considerably deteriorates its performance. The \emph{Coordinate} method also performs reasonably well across the different missing-data scenarios, although it is consistently outperformed by our proposed method.

\begin{figure}[h!]
\centering
\includegraphics[scale=0.55]{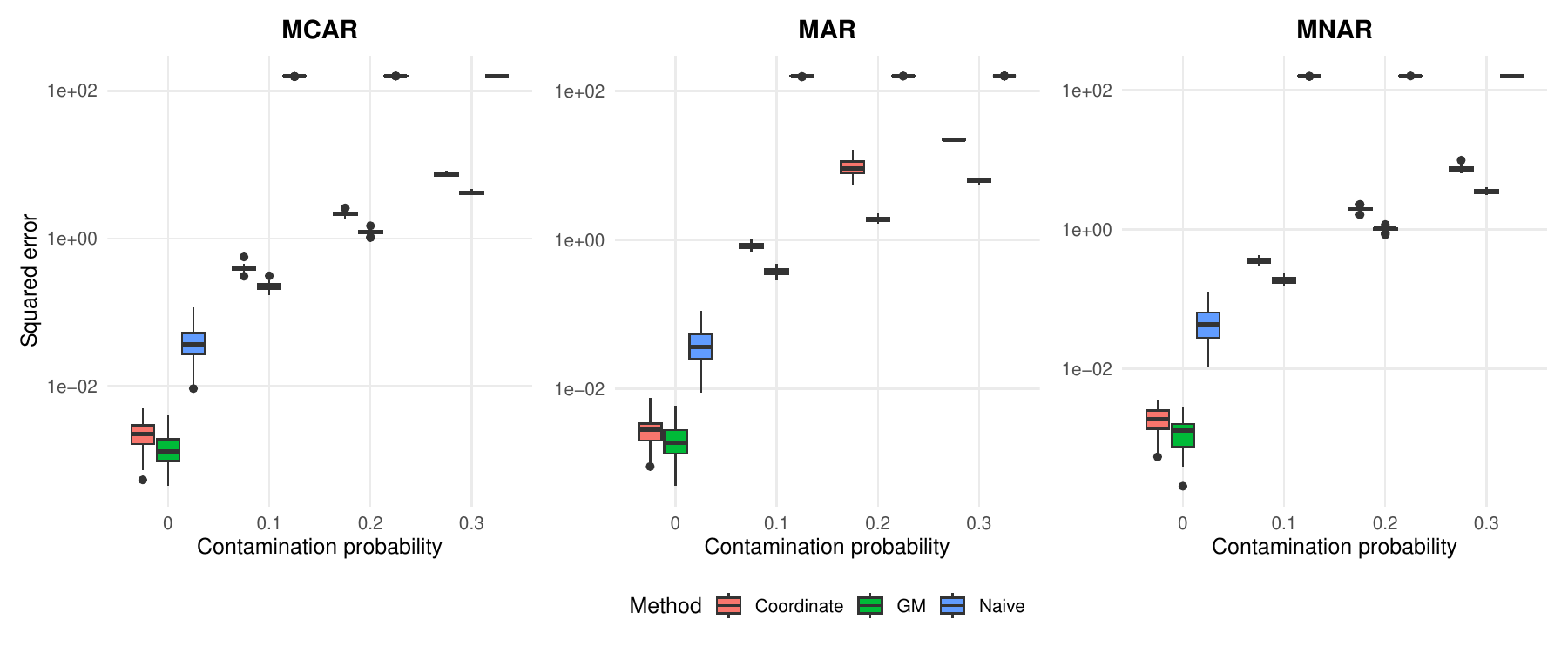}
\caption{Evolution of the quadratic error with respect to the contamination rate under the three missing-data scenarios: MCAR (left), MAR (center), and MNAR (right).}
\label{fig:boxplot}
\end{figure}

In Figure~\ref{fig:boxplot}, we investigate the robustness of the different methods by considering the quadratic error as a function of the contamination rate. Once again, the \emph{Naive} method performs poorly and its performance deteriorates dramatically as soon as the contamination rate reaches $10\%$. This behavior can be explained by the small number of fully observed vectors available to this method. As a consequence, even a relatively small proportion of contaminated observations in the original sample may represent a substantial fraction of the complete observations actually used by the algorithm, thereby strongly affecting the resulting estimate. In contrast, both our method and the \emph{Coordinate} method remain robust in the presence of outliers. Moreover, the advantage of our method over the \emph{Coordinate} approach becomes increasingly pronounced as the proportion of outliers increases.

\subsection{Estimating the asymptotic variance and building confidence intervals}

In order to construct online asymptotic confidence intervals, one needs to 
recursively estimate the asymptotic covariance matrix. Following 
~\cite{godichon2024online}, we consider a recursive estimator of the inverse Hessian. 
To this end, let
\[
\overline{H}_{n}
=
\frac{1}{n+1}H_{n}
=
\frac{1}{n+1}
\left(
H_{0}+\sum_{k=1}^{n}u_{k}u_{k}^{T}
\right),
\]
where
\[
u_{k}
=
\frac{\sqrt{\left\|P_{S_{k}}\left( X_{k}-m_{k-1} \right)\right\|}}{\alpha_{k}}
\left(
\frac{ P_{S_{k}} \left( X_{k} - m_{k-1} - \alpha_{k}Z_{k}\right)}{\left\|  P_{S_{k}} \left( X_{k} - m_{k-1} - \alpha_{k}Z_{k}\right) \right\|}
-
\frac{P_{S_{k}}\left(X_{k} - m_{k-1}\right)}{\left\| P_{S_{k}}\left(X_{k} - m_{k-1}\right) \right\|}
\right),
\]
and $(Z_k)_{k\geq 1}$ is a sequence of independent standard Gaussian 
vectors and $\alpha_{k} = 1/k$. The inverse of $H_n$ can then be updated recursively using the 
Sherman--Morrison formula:
\[
H_{n+1}^{-1}
=
H_{n}^{-1}
-
\frac{
H_{n}^{-1}u_{n+1}u_{n+1}^{T}H_{n}^{-1}
}{
1+u_{n+1}^{T}H_{n}^{-1}u_{n+1}
}.
\]
Similarly, the covariance matrix $\Sigma$ can be estimated online by setting
\[
\overline{\Sigma}_{n+1} = \frac{1}{n+2}\Sigma_{n+1}, \qquad \Sigma_{n+1} = \Sigma_n+s_{n+1}s_{n+1}^{T},
\]
where
\[
s_{n+1} = \frac{P_{S_{n+1}}\left( X_{n+1}-m_n \right)} {\left\|P_{S_{n+1}} \left( X_{n+1}-m_n \right)\right\|}.
\]
For both estimators, the unknown geometric median $m$ is replaced by the 
non-averaged stochastic gradient estimate $m_n$, rather than its averaged 
counterpart. Although the non-averaged estimates may be slightly less 
accurate, they react more rapidly to newly observed data, which makes them 
particularly suitable for these recursive updates.
Finally, since
\[
\overline{H}_{n}^{-1}
\overline{\Sigma}_{n}
\overline{H}_{n}^{-1}
=
(n+1)H_{n}^{-1}\Sigma_{n}H_{n}^{-1},
\]
the estimator of the asymptotic covariance matrix can itself be updated 
recursively without performing any matrix--matrix multiplication. More 
precisely, $H_{n+1}^{-1}\Sigma_{n+1}H_{n+1}^{-1}$ can be obtained from 
$H_n^{-1}\Sigma_nH_n^{-1}$ using only matrix--vector products and rank-one 
updates, resulting in a computational cost of order $\mathcal{O}(d^2)$ 
per iteration. Indeed,
\[
\begin{aligned}
& H_{n+1}^{-1}\Sigma_{n+1}H_{n+1}^{-1}
= H_n^{-1}\Sigma_nH_n^{-1} 
-\frac{
(H_n^{-1}u_{n+1})
\left(H_n^{-1}\Sigma_nH_n^{-1}u_{n+1}\right)^{T}
}{
1+u_{n+1}^{T}H_n^{-1}u_{n+1}
}\\
&-\frac{
\left(H_n^{-1}\Sigma_nH_n^{-1}u_{n+1}\right)
(H_n^{-1}u_{n+1})^{T}
}{
1+u_{n+1}^{T}H_n^{-1}u_{n+1}
} +\frac{
u_{n+1}^{T}H_n^{-1}\Sigma_nH_n^{-1}u_{n+1}
}{
\left(1+u_{n+1}^{T}H_n^{-1}u_{n+1}\right)^2
}
(H_n^{-1}u_{n+1})(H_n^{-1}u_{n+1})^{T}\\
&+
\left(
H_n^{-1}s_{n+1}
-
\frac{
H_n^{-1}u_{n+1}u_{n+1}^{T}H_n^{-1}s_{n+1}
}{
1+u_{n+1}^{T}H_n^{-1}u_{n+1}
}
\right) 
\left(
H_n^{-1}s_{n+1}
-
\frac{
H_n^{-1}u_{n+1}u_{n+1}^{T}H_n^{-1}s_{n+1}
}{
1+u_{n+1}^{T}H_n^{-1}u_{n+1}
}
\right)^{T}.
\end{aligned}
\]
Then, denoting $V_{n}=(n+1)H_{n}^{-1}\Sigma_{n}H_{n}^{-1}$ the recursive estimate of the asymptotic variance, one can construct online asymptotic confidence intervals for each coordinate of the form

\[
\left[ \overline{m}_{n}[i] + q_{1-\alpha/2}\sqrt{\frac{  V_{n}[i,i]}{n}},
;
\overline m_{n}[j]
+
q_{1-\alpha/2}\sqrt{\frac{ V_{n}[i,i]}{n}}
\right] ,
\]
where $q_{1-\alpha/2}$ is the quantile of order $1-\alpha/2$ of the standard Gaussian law.

\begin{figure}[h!]
\centering
 \includegraphics[scale=0.5]{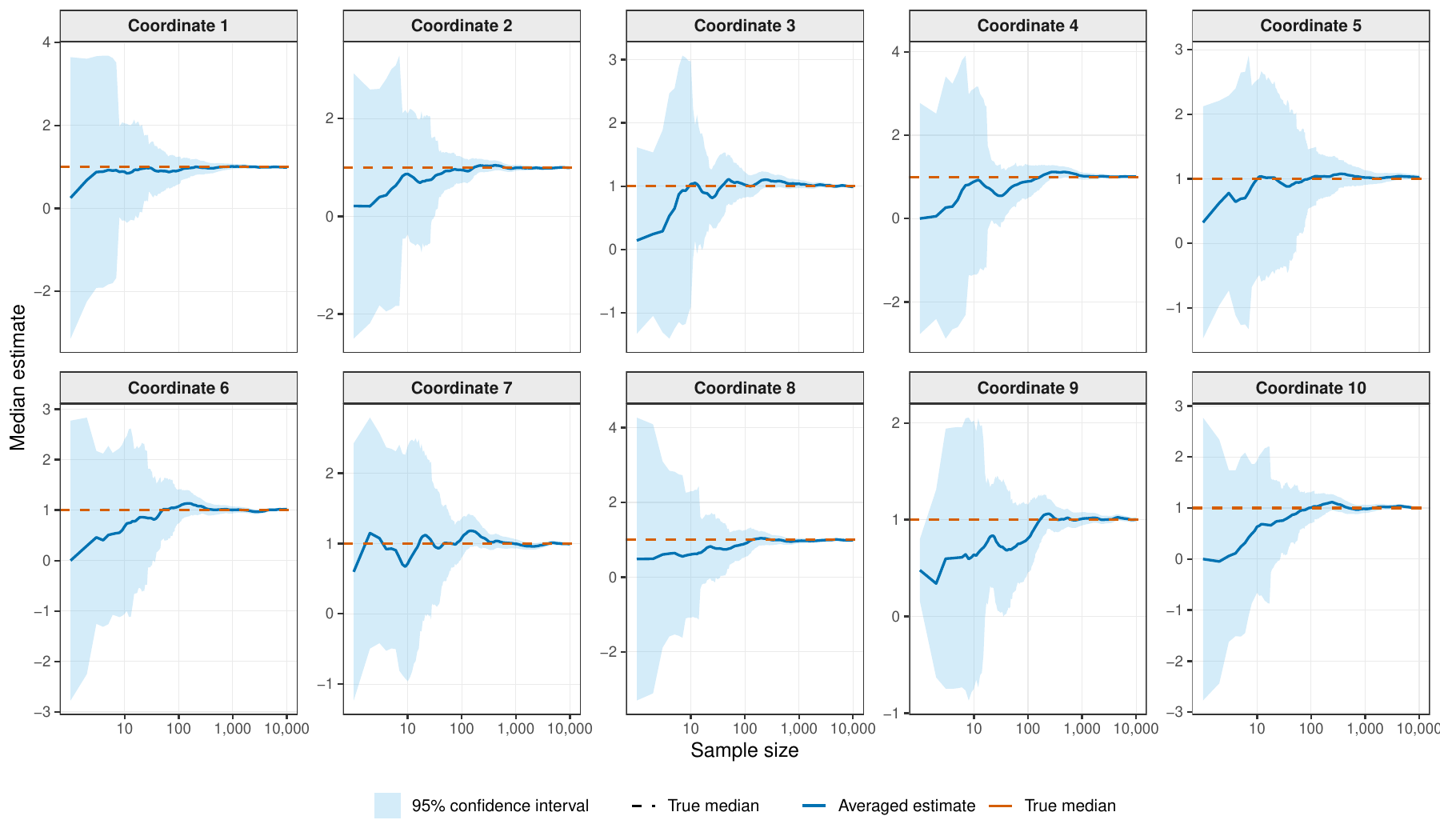}
\caption{Evolution of the averaged geometric median estimator and its estimated $95\%$ confidence intervals for each coordinate. The horizontal dashed line corresponds to the true value.}
\label{fig:TLC}
\end{figure}

We now consider MAR scenario without contamination. 
Figure~\ref{fig:TLC} displays, for each of the ten coordinates, the evolution of the averaged estimator together with its estimated  $95\%$  confidence interval. The horizontal dashed line represents the true median coordinate, equal to $\mathbf 1_{10}=(1,\ldots,1)^\top$.
The confidence intervals become progressively narrower as the sample size increases, consistently with the $n^{-1/2}$ rate predicted by the central limit theorem. The trajectories of the averaged estimates also become increasingly stable. This experiment illustrates that the proposed recursive estimators of the Hessian and covariance matrices can be used to perform online statistical inference without storing the observations.

We now investigate the convergence in distribution of

\[
T_j:=\frac{
\sqrt{n}\left(\overline m_n[j]-m[j]\right)
}{
\sqrt{V_n[j,j]}
}.
\]

\begin{figure}[!ht]
\centering
 \includegraphics[scale=0.5]{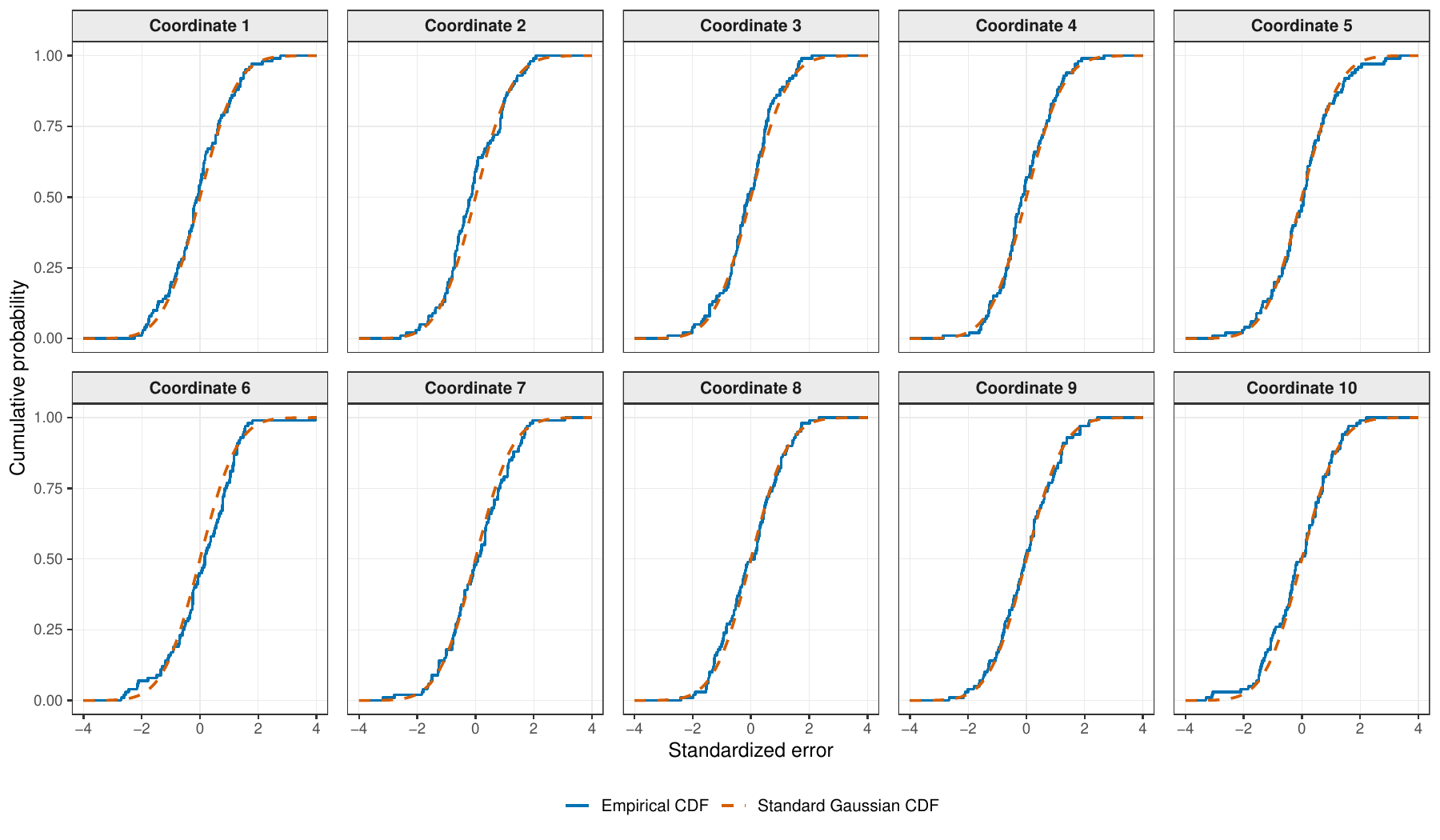}
\caption{Empirical cumulative distribution functions of the $T_{j}$ compared with the cumulative distribution function of the standard Gaussian distribution.}
\label{fig:CDF}
\end{figure}

To this end, we now consider a sample size of \(n=50\,000\). Figure~\ref{fig:CDF} compares, coordinate by coordinate, the empirical cumulative distribution function of the statistics \(T_j\) with the cumulative distribution function of a standard Gaussian random variable. We observe that the empirical distribution functions are overall close to the standard Gaussian cumulative distribution function. These numerical results therefore provide further support for the asymptotic normality of the proposed estimator and illustrate the relevance of our approach for statistical inference.

\section{Empirical evaluation on real data}\label{sec:empirevalrealdata}

We illustrate the proposed procedure on the Melb dataset, which contains information on residential properties in Melbourne, Australia. We consider seven numerical variables: \texttt{BuildingArea}, the building area; \texttt{YearBuilt}, the year of construction; \texttt{Car}, the number of car parking spaces; \texttt{Rooms}, the number of rooms; \texttt{Price}, the property price in Australian dollars; \texttt{Distance}, the distance from Melbourne's central business district in kilometres; and \texttt{Landsize}, the land area. Each property is thus represented by a partially observed vector in $\mathbb{R}^{7}$ with possible outliers.

These variables describe different aspects of the properties and are measured on markedly different scales. We therefore robustly standardize them before applying the algorithm, to prevent their original units from dominating the Euclidean distances while limiting the influence of extreme observations on the preprocessing step. Missing entries are preserved, and the estimation procedure operates directly on the available coordinates.

\begin{figure}[h!]
    \centering
    \includegraphics[width=\textwidth]{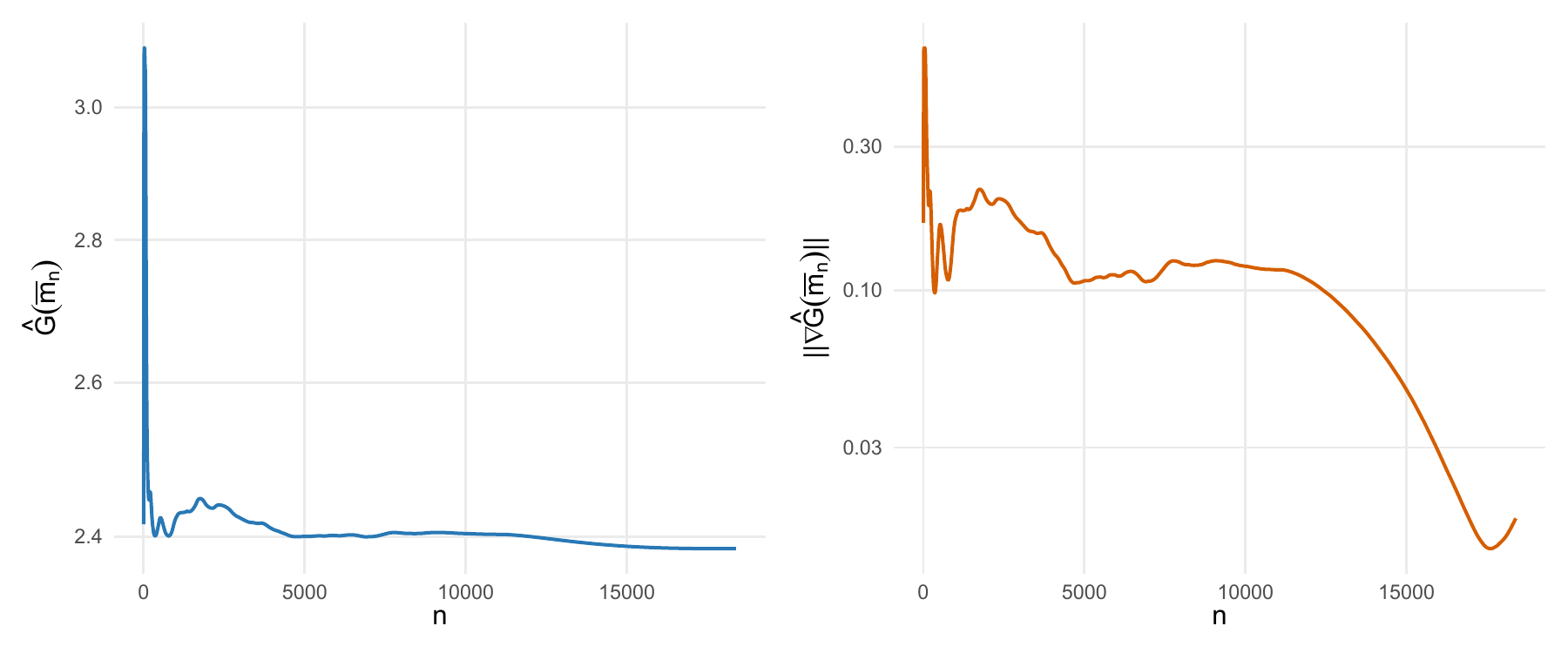}
    \caption{Evolution of the empirical objective $\widehat{G}(\theta_n)$ (left) and gradient norm $\|\nabla \widehat{G}(\theta_n)\|$ (right) evaluated at the averaged estimators.}
    \label{fig::real_data}
\end{figure}

To assess the numerical behavior of the averaged estimators $\overline{m}_n$, we evaluate the empirical objective $\widehat{G}(\overline{m}_n)$ and the Euclidean norm of its gradient $\|\nabla \widehat{G}(\overline{m}_n)\|$.  
Figure~\ref{fig::real_data} shows that both the empirical objective and the norm of its gradient decrease as the iterations progress, with the latter appearing to approach zero relatively quickly.

\bibliographystyle{apalike}
\bibliography{ref_old}

\begin{thebibliography}{}

\bibitem[Ayme et~al., 2023]{ayme2023naive}
Ayme, A., Boyer, C., Dieuleveut, A., and Scornet, E. (2023).
\newblock Naive imputation implicitly regularizes high-dimensional linear models.
\newblock In {\em International Conference on Machine Learning}, pages 1320--1340. PMLR.

\bibitem[Ayme et~al., 2024]{ayme2024random}
Ayme, A., Boyer, C., Dieuleveut, A., and Scornet, E. (2024).
\newblock Random features models: a way to study the success of naive imputation.
\newblock {\em arXiv preprint arXiv:2402.03839}.

\bibitem[Cardot et~al., 2017]{cardot2017online}
Cardot, H., C{\'e}nac, P., and Godichon-Baggioni, A. (2017).
\newblock Online estimation of the geometric median in hilbert spaces: Nonasymptotic confidence balls.

\bibitem[Cardot et~al., 2013]{cardot2013efficient}
Cardot, H., C{\'e}nac, P., and Zitt, P.-A. (2013).
\newblock Efficient and fast estimation of the geometric median in hilbert spaces with an averaged stochastic gradient algorithm.
\newblock {\em Bernoulli}, 19(1):18--43.

\bibitem[Gadat and Panloup, 2017]{gadat2017optimal}
Gadat, S. and Panloup, F. (2017).
\newblock Optimal non-asymptotic bound of the ruppert-polyak averaging without strong convexity.
\newblock {\em arXiv preprint arXiv:1709.03342}.

\bibitem[Godichon-Baggioni, 2016]{godichon2016estimating}
Godichon-Baggioni, A. (2016).
\newblock Estimating the geometric median in hilbert spaces with stochastic gradient algorithms: Lp and almost sure rates of convergence.
\newblock {\em Journal of Multivariate Analysis}, 146:209--222.

\bibitem[Godichon-Baggioni, 2019a]{godichon2019p}
Godichon-Baggioni, A. (2019a).
\newblock Lp and almost sure rates of convergence of averaged stochastic gradient algorithms: locally strongly convex objective.
\newblock {\em ESAIM: Probability and Statistics}, 23:841--873.

\bibitem[Godichon-Baggioni, 2019b]{godichon2019online}
Godichon-Baggioni, A. (2019b).
\newblock Online estimation of the asymptotic variance for averaged stochastic gradient algorithms.
\newblock {\em Journal of Statistical Planning and Inference}, 203:1--19.

\bibitem[Godichon-Baggioni et~al., 2024]{godichon2024online}
Godichon-Baggioni, A., Robin, S.~S., and Sansonnet, L. (2024).
\newblock Online and offline robust multivariate linear regression.
\newblock {\em arXiv preprint arXiv:2404.19496}.

\bibitem[Haldane, 1948]{haldane1948note}
Haldane, J. (1948).
\newblock Note on the median of a multivariate distribution.
\newblock {\em Biometrika}, 35(3-4):414--417.

\bibitem[Jakubowski, 1988]{jakubowski1988tightness}
Jakubowski, A. (1988).
\newblock Tightness criteria for random measures with application to the principle of conditioning in hilbert spaces.
\newblock {\em Probability and Mathematical Statistics}, 9:95--114.

\bibitem[Jones, 1996]{jones1996indicator}
Jones, M.~P. (1996).
\newblock Indicator and stratification methods for missing explanatory variables in multiple linear regression.
\newblock {\em Journal of the American statistical association}, 91(433):222--230.

\bibitem[Kemperman, 1987]{kemperman1987median}
Kemperman, J.~H. (1987).
\newblock The median of a finite measure on a banach space.
\newblock {\em Statistical data analysis based on the L1-norm and related methods (Neuch{\^a}tel, 1987)}, pages 217--230.

\bibitem[Little and Rubin, 2019]{little2019statistical}
Little, R.~J. and Rubin, D.~B. (2019).
\newblock {\em Statistical analysis with missing data}.
\newblock John Wiley \& Sons.

\bibitem[Loh and Wainwright, 2011]{loh2011high}
Loh, P.-L. and Wainwright, M.~J. (2011).
\newblock High-dimensional regression with noisy and missing data: Provable guarantees with non-convexity.
\newblock {\em Advances in neural information processing systems}, 24.

\bibitem[Ma and Needell, 2017]{ma2017stochastic}
Ma, A. and Needell, D. (2017).
\newblock Stochastic gradient descent for linear systems with missing data.
\newblock {\em arXiv preprint arXiv:1702.07098}.

\bibitem[Moulines and Bach, 2011]{moulines2011non}
Moulines, E. and Bach, F. (2011).
\newblock Non-asymptotic analysis of stochastic approximation algorithms for machine learning.
\newblock {\em Advances in neural information processing systems}, 24.

\bibitem[Pelletier, 2000]{pelletier2000asymptotic}
Pelletier, M. (2000).
\newblock Asymptotic almost sure efficiency of averaged stochastic algorithms.
\newblock {\em SIAM Journal on Control and Optimization}, 39(1):49--72.

\bibitem[Robbins and Monro, 1951]{robbins1951stochastic}
Robbins, H. and Monro, S. (1951).
\newblock A stochastic approximation method.
\newblock {\em The Annals of Mathematical Statistics}, 22(3):400--407.

\bibitem[Robbins and Siegmund, 1971]{robbins1971convergence}
Robbins, H. and Siegmund, D. (1971).
\newblock A convergence theorem for non negative almost supermartingales and some applications.
\newblock In {\em Optimizing methods in statistics}, pages 233--257. Elsevier.

\bibitem[RUBIN, 1976]{rubin1976inference}
RUBIN, D.~B. (1976).
\newblock Inference and missing data.
\newblock {\em Biometrika}, 63(3):581--592.

\bibitem[Ruppert, 1988]{ruppert1988efficient}
Ruppert, D. (1988).
\newblock Efficient estimations from a slowly convergent robbins-monro process.
\newblock Technical report, Cornell University Operations Research and Industrial Engineering.

\bibitem[Sportisse et~al., 2020]{sportisse2020debiasing}
Sportisse, A., Boyer, C., Dieuleveut, A., and Josse, J. (2020).
\newblock Debiasing averaged stochastic gradient descent to handle missing values.
\newblock {\em Advances in Neural Information Processing Systems}, 33:12957--12967.

\bibitem[Vardi and Zhang, 2000]{vardi2000multivariate}
Vardi, Y. and Zhang, C.-H. (2000).
\newblock The multivariate l 1-median and associated data depth.
\newblock {\em Proceedings of the National Academy of Sciences}, 97(4):1423--1426.

\bibitem[Weiszfeld, 1937]{weiszfeld1937point}
Weiszfeld, E. (1937).
\newblock On the point for which the sum of the distances to n given points is minimum.
\newblock {\em Tohoku Mathematical Journal, First Series}, 43:355--386.

\end{thebibliography}
\appendix
\section{Auxiliary results and proofs}

We first recall the statements and proofs of the auxiliary lemmas that will be used throughout the subsequent proofs.

\begin{thm*}[\cite{robbins1971convergence}]\label{thm:robbinsSiegmund}
Let $(V_n)_{n \ge 0}$, $(A_n)_{n \ge 0}$, $(B_n)_{n \ge 0}$, and $(C_n)_{n \ge 0}$ 
be sequences of nonnegative real-valued random variables adapted to a filtration 
$(\mathcal{F}_n)_{n \ge 0}$. Suppose that
\[
\mathbb{E}[V_{n+1} \mid \mathcal{F}_n]
\le (1 + A_n) V_n + B_n - C_n,
\]
and that the sequences $(A_n)$ and $(B_n)$ satisfy
\[
\sum_{n \ge 0} A_n < +\infty \quad \text{a.s.}
\qquad \text{and} \qquad
\sum_{n \ge 0} B_n < +\infty \quad \text{a.s.}
\]

Then $(V_n)$ converges almost surely to a finite random variable $V_\infty$, and
\[
\sum_{n \ge 0} C_n < +\infty 
\quad \text{almost surely.}
\]
\end{thm*}

\begin{prop}\label{prop:prop2}
Let $(\gamma_{t})_{n \geq 0}$ and $(\nu_{n})_{n \geq 0}$ be some positive and decreasing sequences and let $(\delta_{t})_{t \geq 0}$ a positive sequence,  satisfying the following:
\begin{itemize}
\item The sequence $\delta_{t}$ follows the recursive relation:
\begin{align} \label{majdeltan+1eta=0}
\delta_{n+1} \leq \left( 1 -  \omega \gamma_{n+1}  \right) \delta_{n} + \nu_{n+1} \gamma_{n+1},
\end{align}
with $\delta_{0} \geq 0$ and $ \omega > 0$.
\item Let $\gamma_{n} = c_{\gamma}n^{-\alpha}$ with $\alpha \in (1/2,1)$.
\item Let $n_{0} = \inf \left\{ n\geq 0\, :  \omega \gamma_{n+1} \leq 1 \right\}$.
\end{itemize}
Then, for all $n \geq \max \lbrace 3 , n_{0} \rbrace$, we have the upper bound:
\[
\delta_{n} \leq \exp \left( - \frac{1}{4}\omega c_{\gamma}n^{1-\alpha} \right)  \exp \left( \frac{1}{4}\omega c_{\gamma} \left( n_{0} +1 \right)^{1-\alpha} \right) \left( \sum_{k= n_{0}+1}^{n} \gamma_{k}\nu_{k} +  \delta_{n_{0}} \right) + \frac{1}{\omega}\nu_{\left\lceil \frac{n}{2} \right\rceil -1}.
\]
\end{prop}

\begin{proof}
For integers $a,b$, define
\[
P_{a,b}:=\prod_{j=a}^{b}(1-\omega\gamma_j),
\]
with the convention that an empty product equals one. By the definition of $n_0$ and the monotonicity of $(\gamma_n)$, we have $0\leq 1-\omega\gamma_j\leq 1$ for every $j\geq n_0+1$. Iterating \eqref{majdeltan+1eta=0} therefore yields
\[
\delta_n\leq P_{n_0+1,n}\delta_{n_0}+\sum_{k=n_0+1}^{n}\gamma_k\nu_kP_{k+1,n}.
\]
Fix $n\geq\max\{3,n_0\}$ and set
\[
m:=\left\lceil\frac n2\right\rceil-1,
\qquad
\ell:=\max\{n_0,m\}.
\]
Since $\delta_{n_0}\geq0$ and all the factors in the products belong to $[0,1]$, splitting the sum at $\ell$ gives
\[
\delta_n\leq P_{\ell+1,n}\left(\delta_{n_0}+\sum_{k=n_0+1}^{\ell}\gamma_k\nu_k\right)+\sum_{k=\ell+1}^{n}\gamma_k\nu_kP_{k+1,n}.
\]
By the monotonicity of $(\nu_k)$ and the identity $\omega\gamma_kP_{k+1,n}=P_{k+1,n}-P_{k,n}$, the second term satisfies
\[
\sum_{k=\ell+1}^{n}\gamma_k\nu_kP_{k+1,n}
\leq\nu_m\sum_{k=\ell+1}^{n}\gamma_kP_{k+1,n}
=\frac{\nu_m}{\omega}(1-P_{\ell+1,n})
\leq\frac{\nu_m}{\omega}.
\]
We next show that
\[
P_{\ell+1,n}\leq\exp\left(-\frac{\omega c_\gamma}{4}\left[n^{1-\alpha}-(n_0+1)^{1-\alpha}\right]\right).
\]
If $n\leq n_0+1$, the right-hand side is at least one, so the inequality follows from $P_{\ell+1,n}\leq1$. Suppose now that $n>n_0+1$. Using $1-x\leq e^{-x}$, we obtain
\[
P_{\ell+1,n}\leq\exp\left(-\omega\sum_{j=\ell+1}^{n}\gamma_j\right).
\]
If $m\geq n_0$, then $\ell=m<n/2$, and hence
\[
\sum_{j=\ell+1}^{n}\gamma_j
\geq c_\gamma(n-m)n^{-\alpha}
\geq\frac{c_\gamma}{2}n^{1-\alpha}
\geq\frac{c_\gamma}{4}\left[n^{1-\alpha}-(n_0+1)^{1-\alpha}\right].
\]
If $m<n_0$, then $\ell=n_0$, and an integral comparison gives
\begin{align*}
\sum_{j=\ell+1}^{n}\gamma_j
&\geq c_\gamma\int_{n_0+1}^{n+1}x^{-\alpha}\,dx\\
&=\frac{c_\gamma}{1-\alpha}\left[(n+1)^{1-\alpha}-(n_0+1)^{1-\alpha}\right]\\
&\geq\frac{c_\gamma}{4}\left[n^{1-\alpha}-(n_0+1)^{1-\alpha}\right].
\end{align*}
The desired bound on the product follows in both cases.
Combining these estimates and using the nonnegativity of all the terms inside the parentheses, we conclude that
\[
\delta_n\leq
\exp\left(-\frac{\omega c_\gamma}{4}n^{1-\alpha}\right)
\exp\left(\frac{\omega c_\gamma}{4}(n_0+1)^{1-\alpha}\right)
\left(\delta_{n_0}+\sum_{k=n_0+1}^{n}\gamma_k\nu_k\right)
+\frac{1}{\omega}\nu_{\left\lceil n/2\right\rceil-1}.
\]
\end{proof}

\begin{thm}[Martingale Central Limit Theorem: \cite{jakubowski1988tightness}]\label{thm:tlc}
Let $(M_n)$ be a square-integrable martingale. Assume that there exists an increasing sequence $(a_n)$ with $a_n \to \infty$ and a matrix $\Gamma$ such that
\[
a_n^{-1}\langle M\rangle_n
\xrightarrow[n\to\infty]{\mathbb{P}}
\Gamma,
\]
and that the Lindeberg condition holds, namely, for every $\varepsilon>0$,
\[
a_n^{-1}
\sum_{k=1}^{n}
\mathbb{E}\left[
\|M_k-M_{k-1}\|^2
\mathbf{1}_{\{
\|M_k-M_{k-1}\|\geq \varepsilon a_n^{1/2}
\}}
\right]
\xrightarrow[n\to\infty]{\mathbb{P}}
0.
\]
Then
\[
a_n^{-1/2}M_n
\xrightarrow[n\to\infty]{\mathcal{L}}
\mathcal{N}(0,\Gamma).
\]
\end{thm}

\subsection{Proof of Section~\ref{sec:general_framework}}
\subsubsection{Proof of Lemma~\ref{lemma:strictconvexityGsl}}

Let $h_1,h_2\in\operatorname{Im}(P_{s_j^*})$ with $h_1\neq h_2$. For $\lambda\in(0,1)$, set
\[
h_\lambda=\lambda h_1+(1-\lambda)h_2.
\]
We prove that
\[
\tilde G_{s_j^*}(h_\lambda)
<
\lambda \tilde G_{s_j^*}(h_1)
+
(1-\lambda)\tilde G_{s_j^*}(h_2).
\]
By the triangle inequality, for every realization of $X$,
\[
\begin{aligned}
\|P_{s_j^*}X-h_\lambda\|
&=
\|\lambda(P_{s_j^*}X-h_1)+(1-\lambda)(PX-h_2)\| \\
&\le
\lambda\|P_{s_j^*}X-h_1\|
+
(1-\lambda)\|P_{s_j^*}X-h_2\|.
\end{aligned}
\]
Taking conditional expectations given $S=s_j^*$ yields
\[
\tilde G_{s_j^*}(h_\lambda)
\le
\lambda \tilde G_{s_j^*}(h_1)
+
(1-\lambda)\tilde G_{s_j^*}(h_2).
\]
Suppose that equality holds in the above inequality. Since the integrand is nonnegative, equality must hold almost surely. Hence, almost surely,
\[
\|\lambda(P_{s_j^*}X-h_1)+(1-\lambda)(P_{s_j^*}X-h_2)\|
=
\lambda\|P_{s_j^*}X-h_1\|
+
(1-\lambda)\|P_{s_j^*}X-h_2\|.
\]
This is the equality case in the triangle inequality. Therefore, almost surely, the vectors $P_{s_j^*}X-h_1$ and $P_{s_j^*}X-h_2$ are collinear and point in the same direction. Equivalently, there exists $t\ge 0$ such that
\[
P_{s_j^*}X-h_1 = t(P_{s_j^*}X)(P_{s_j^*}X-h_2)
\]
In either case, $P_{s_j^*}X$ lies in the affine line generated by $h_1$ and $h_2$,
\[
\operatorname{Aff}(h_1,h_2)
=
\{h_1+s(h_2-h_1):s\in\mathbb R\}.
\]
Thus equality in expectation would imply that $P_{s_j^*}X$ is almost surely supported on the line $\operatorname{Aff}(h_1,h_2)$. By Assumption~2, the conditional distribution of $P_{s_j^*}X$ given $S=s_j^*$ is not supported on a line. Contradiction. Therefore the inequality is strict, and $\tilde G_{s_j^*}$ is strictly convex on $\operatorname{Im}(P_{s_j^*})$.

\subsubsection{Proof of Lemma~\ref{lemma:strictconvexityG}}

Let $h_1,h_2\in\mathbb{R}^d$ with $h_1\neq h_2$. By Assumption~3, the union of the subsets covers all coordinates:
\[
\bigcup_{j=1}^k s_j^* = \{1,\ldots,d\}.
\]
Hence, there exists at least one $j_0 \in \{1,\ldots,k\}$ such that $h_1$ and $h_2$ differ on at least one coordinate in $s_{j_0}^*$, which means that their projections are distinct:
\[
P_{s_{j_0}^*}h_1 \neq P_{s_{j_0}^*}h_2.
\]
Since \(P_{s_{j_0}^*}\) is an orthogonal projection, this implies that for any observed set \(S\) containing \(s_{j_0}^*\), we also have
\[
P_S h_1 \neq P_S h_2.
\]
By Lemma~\ref{lemma:strictconvexityGsl}, the function \(\tilde{G}_{s_{j_0}^*}\) is strictly convex on \(\operatorname{Im}(P_{s_{j_0}^*})\). Since \(P_S X\) contains all the coordinates in \(s_{j_0}^*\), the same strict convexity holds for \(\tilde{G}_S\) on \(\operatorname{Im}(P_S)\).

Now, let \(\lambda \in (0,1)\) and set \(h_\lambda = \lambda h_1+(1-\lambda)h_2\). We can write the objective function using the law of total expectation:
\[
\tilde{G}(h_\lambda)= \mathbb{E}\Big[\|P_S(X-h_\lambda)\| \Big] = \sum_{s \in M} \mathbb{P}[S=s] \tilde{G}_s(h_\lambda)
\]

For any observation pattern \(s\) such that \(s_{j_0}^* \subset s\), the convexity of the norm gives
\[
\tilde{G}_s(h_\lambda) \le \lambda \tilde{G}_s(h_1) + (1-\lambda) \tilde{G}_s(h_2),
\]
and the inequality is strict because $\tilde{G}_s$ is strictly convex and $P_s h_1 \neq P_s h_2$.
For other patterns $s$, the convexity of the norm simply gives
\[
\tilde{G}_s(h_\lambda) \le \lambda \tilde{G}_s(h_1) + (1-\lambda) \tilde{G}_s(h_2).
\]
\noindent
Since $\mathbb{P}[s_{j_0}^* \subset S] > 0$ by Assumption~3, the weight $\sum_{s \supset s_{j_0}^*} \mathbb{P}[S=s]$ is strictly positive. Summing the inequalities with these weights yields
\[
\tilde{G}(h_\lambda)
< \lambda \tilde{G}(h_1) + (1-\lambda)\tilde{G}(h_2).
\]
Thus, $\tilde{G}$ is strictly convex on $\mathbb{R}^d$.

\subsection{Proof of Section~\ref{sec:consistency}}

\subsubsection{Proof of Theorem~\ref{thm:consistency}}

The proof follows the same strategy as that employed in \cite{cardot2013efficient}.

We introduce  $g'_{n+1}:=-\frac{P_{S_{n+1}}(X_{n+1}-m_n)}{\|P_{S_{n+1}}(X_{n+1}-m_n)\|}$
which provides an unbiased estimate of the gradient of the objective function at $h = m_n$:
\[
\mathbb{E}\left[g'_{n+1}\mid\mathcal F_n\right]
=
\nabla \tilde G(m_n),
\]
where $\mathcal F_n := \sigma(P_{S_1}X_1,\ldots,P_{S_n}X_n,S_1,\ldots,S_n)$.

Let
$
V_n:=\|m_n-m\|^2 .
$
Using the recursive definition of $m_n$ and conditioning with respect to $\mathcal F_n$, we obtain
\begin{align*}
\mathbb E[V_{n+1}\mid\mathcal F_n]
&=
\mathbb E\left[
\|m_n-m-\gamma_{n+1}g'_{n+1}\|^2
\mid\mathcal F_n
\right]
\\
&\leq
V_n+\gamma_{n+1}^2
-2\gamma_{n+1}
\langle m_n-m,\nabla\tilde G(m_n)\rangle ,
\end{align*}
since $\|g'_{n+1}\|\leq1$ and $\langle m_n-m,\nabla\tilde G(m_n)\rangle > 0$. Then, Robbins--Siegmund's theorem yields
\begin{equation}
    \sum_{n\geq0}
\gamma_{n+1}
\langle m_n-m,\nabla\tilde G(m_n)\rangle
<\infty
\qquad\text{a.s.}
\label{ineq:series}
\end{equation}
and that $(V_n)$ converges almost surely towards a finite random variable.

By convexity of $\tilde G$,
\[
\langle\nabla\tilde G(m_n),m_n-m\rangle
\geq
\tilde G(m_n)-\tilde G(m).
\]
Hence,
\[
\sum_{n\geq0}
\gamma_{n+1}
\bigl(\tilde G(m_n)-\tilde G(m)\bigr)
<\infty
\qquad\text{a.s.}
\]
Now, let $\varepsilon \in (0,1)$ and define the compact set $A_\varepsilon := \{ \omega : \varepsilon \le \|m_n(\omega) - m\| \le \varepsilon^{-1} \}$. We restrict ourselves to $\varepsilon\in(0,1)$ so that $\varepsilon<\varepsilon^{-1}$, and the corresponding compact sets cover all possible strictly positive and finite values of $\|m_n-m\|$. Let us also define the event $\Omega_\varepsilon$, on which the sequence eventually stays in $A_\varepsilon$:
$$
\Omega_\varepsilon
:=
\Bigl\{
\omega \;\Big|\; \exists n_\varepsilon(\omega) \text{ such that } 
\forall n \ge n_\varepsilon(\omega),\; 
\varepsilon < \| m_n(\omega) - m \| < \varepsilon^{-1}
\Bigr\}.
$$
\noindent
Since $\tilde G$ is continuous and $m$ is its unique minimizer,
\[
\tilde G(x) - \tilde G(m) > 0 \quad \text{for all } x \neq m.
\]
By compactness of $A_\varepsilon$, define:
\[
c_\varepsilon := \inf_{\omega \in A_\varepsilon} \bigl( \tilde G(m_n(\omega)) - \tilde G(m) \bigr) > 0.
\]
Then, for all $n \ge n_\varepsilon(\omega)$,
\[
\tilde G(m_n(\omega)) - \tilde G(m) \ge c_\varepsilon.
\]
Hence,
\[
\sum_{n \ge 1} \gamma_n \bigl( \tilde G(m_n) - \tilde G(m) \bigr)
\ge c_\varepsilon \sum_{n \ge n_\varepsilon(\omega)} \gamma_n.
\]
Since $\sum_{n \ge 1} \gamma_n = \infty$, the right-hand side diverges, which contradicts the finiteness established in~\eqref{ineq:series}.  
Therefore,
\[
\mathbb P\left[\Omega_\varepsilon \right] = 0.
\]
$(V_n)$ converges almost surely to a finite limit denoted $V_{\infty}$. Take $c \in (0,1)$ and consider the event
\[
\{ V_\infty \in [c, c^{-1}] \}.
\]
By the definition of convergence, for any $\delta > 0$ there exists $N(\omega)$ such that for all $n \ge N(\omega)$,
\[
|V_n(\omega) - V_\infty(\omega)| < \delta.
\]
Take $\delta = c/2$, then for all large $n$,
\[
V_\infty(\omega) - \frac{c}{2} < V_n(\omega) < V_\infty(\omega) + \frac{c}{2}.
\]
Since $V_\infty(\omega) \ge c$, we have $V_n(\omega) > c/2$.  Since $V_\infty(\omega) \le c^{-1}$, we have $V_n(\omega) < c^{-1} + c/2 < (c/2)^{-1}$ this inequality holds for $c \in (0,1)$.
Hence, for $n$ sufficiently large,
\[
\frac{c}{2} < V_n(\omega) < (c/2)^{-1},
\]
so $\omega \in \Omega_{c/2}$. Therefore,
\[
\{ V_\infty \in [c, c^{-1}] \} \subset \Omega_{c/2}.
\]

Since $\mathbb P\left[\Omega_{c/2}\right] = 0$, the event $\{ V_\infty \in [c, c^{-1}] \}$ has probability zero.  
The only possible limit is thus $V_\infty = 0$. Consequently,
\[
m_n\xrightarrow[n \to \infty]{\text{a.s}} m .
\]

\subsection{Proofs of Section 4}
\subsubsection{Proof of Lemma~\ref{lemma:defpos}}
Let $s$ defined as in assumption~\ref{assumption3}, and $h\in\mathbb R^d$, define:
\[
H_s(h)
:=
\mathbb E\left[
\frac{1}{\|P_s(X-h)\|}
\left(
I_d-
\frac{P_s(X-h)P_s(X-h)^\top}
{\|P_s(X-h)\|^2}
\right)
\,\middle|\,S=s
\right].
\]
By Assumption~4, there exists $T<\infty$ such that
\[
\|H_s(h)\|_{\mathrm{op}}\le T.
\]
Since $\mathcal J_*(h)$ is a finite weighted sum of the matrices
$H_s(h)$, it follows that
\[
\sup_{h\in \mathbb{R}^d} \|\mathcal J^*(h)\|_{\mathrm{op}}<\infty.
\]
We now prove positive definiteness. Let
$v\in\operatorname{Im}(P_{s_j^*})$, $v\neq0$, Since $P_{s_j^*}v=v$,
\[
v^\top \mathcal J^*(h)v
=
\sum_{j =  1}^k\mathbb P \left[S=s_j^* \right]\,v^\top H_{s_j^*}(h)v.
\]
For every $s\in M$, the Cauchy--Schwarz inequality gives
\[
v^\top H_s(h)v
=
\mathbb E\left[
\frac{1}{\|P_s(X-h)\|}
\left(
\|v\|^2-
\frac{\langle P_s(X-h),v\rangle^2}
{\|P_s(X-h)\|^2}
\right)
\,\middle|\,S=s
\right]
\ge 0.
\]
Hence, for $j \in \{1,2,\cdots, k \}$
\[
v^\top \mathcal J_*(h)v
\ge
\mathbb P \left[S=s_j^* \right]\,v^\top H_{s_j^*}(h)v.
\]
We then need to prove that, for every $v\neq0$,
\[
v^\top H_{s_j^*}(h)v>0.
\]
Let
\[
\tilde v=\frac{v}{\|v\|}
\]
and denote by $\psi_{\tilde v}$ the orthogonal projection onto
$\operatorname{span}\{\tilde v\}^{\perp}$. Then
\[
v^\top H_{s_j^*}(h)v
=
\|v\|^2
\mathbb E\left[
\frac{
\|\psi_{\tilde v}(P_{s_j^*}(X-h))\|^2
}{
\|P_{s_j^*}(X-h)\|^3
}
\,\middle|\,S=s_j^*
\right].
\]
Choose a unit vector
$u\in\operatorname{Im}(P_{s_j^*})$ such that $u\perp v$. Since
\[
\langle x,u\rangle
=
\langle\psi_{\tilde v}(x),u\rangle,
\]
the Cauchy--Schwarz inequality yields
\[
\|\psi_{\tilde v}(x)\|^2
\ge
\langle x,u\rangle^2.
\]
Consequently,
\[
v^\top H_{s_j^*}(h)v
\ge
\|v\|^2
\mathbb E\left[
\frac{
\langle P_{s_j^*}(X-h),u\rangle^2
}{
\|P_{s_j^*}(X-h)\|^3
}
\,\middle|\,S=s_j^*
\right].
\]
By Assumption~2, the conditional distribution of
$P_{s_j^*}X$ given $S=s_j^*$ is not supported on a line.
We now handle the possible unboundedness of $P_{s_j^*}X$ by truncation.
Set $Y=P_{s_j^*}X$. For $K>0$, define
\[
E_K=\{\|Y\|\le K\}.
\]
Set $A > 0$, on $E_K$, for every $h\in B(0,A) := \{ h \in \mathbb{R}^d: ||h\| \le A \}$,
\[
\|Y-P_{s_j^*}h\|\le K+A.
\]
Hence
\[
v^\top H_{s_j^*}(h)v
\ge
\frac{\|v\|^2}{(K+A)^3}
\mathbb E\left[
\langle Y-P_{s_j^*}h,u\rangle^2
\mathbf 1_{E_K}
\,\middle|\,S=s_j^*
\right].
\]
Conditioning on $E_K$,
\[
\begin{aligned}
\mathbb E\left[
\langle Y-P_{s_j^*}h,u\rangle^2
\mathbf 1_{E_K}
\,\middle|\,S=s_j^*
\right]
&=
\mathbb P \left[ E_K\mid S=s_j^* \right] \times
\mathbb E\left[
\langle Y-P_{s_j^*}h,u\rangle^2
\,\middle|\,E_K,S=s_j^*
\right].
\end{aligned}
\]
Moreover,
\[
\mathbb E\left[
\langle Y-P_{s_j^*}h,u\rangle^2
\mathbf 1_{E_K}\,\middle|\,E_K,S=s_j^*
\right]
\ge
\operatorname{Var}\left(
\langle Y,u\rangle
\,\middle|\,E_K,S=s_j^*
\right).
\]
Since the conditional distribution of $Y$ given $S=s_j^*$ is
not supported on a line, there exists $K>0$ such that the
conditional distribution of $Y$ given $E_K$ and $S=s_j^*$
is not supported on a line. Indeed, if for every $K$ it were
supported on a line, then, because the events $E_K$ increase
with $K$, all these lines would coincide, and hence $Y$ given
$S=s_j^*$ would be supported on a line, which is a contradiction. Fix such a $K$. On $E_K$, $Y$ is bounded, so the conditional
covariance matrix
\[
\Sigma_K=\operatorname{Cov}\left(Y\mid E_K,S=s_j^*\right)
\]
is well defined and has rank at least $2$. Let
$\lambda_2(\Sigma_K)>0$ be its second largest eigenvalue. For
every unit $v\in\operatorname{Im}(P_{s_j^*})$, there exists a
unit $u\in\operatorname{Im}(P_{s_j^*})$ with $u\perp v$ such
that
\[
\operatorname{Var}\left(
\langle Y,u\rangle
\,\middle|\,E_K,S=s_j^*
\right)
=
u^\top \Sigma_K u
\ge
\lambda_2(\Sigma_K).
\]
Consequently, for such a $K$ and such a $u$,
\[
v^\top H_{s_j^*}(h)v
\ge
\frac{\|v\|^2\,\mathbb P \left[E_K\mid S=s_j^* \right]\,\lambda_2(\Sigma_K)}
{(K+A)^3}
>0,
\]
uniformly for $h\in B(0,A)$. This proves the positive
definiteness of $H_{s_j^*}(h)$ and yields the required lower
bound. Hence $\mathcal J_*(h)$ is positive definite on
$\operatorname{Im}(P_{s_j^*})$.

\subsubsection{Uniform Moment Bounds}
\label{app}

We first establish a uniform bound for the moments of the iterates, which will be used repeatedly in the proofs of the convergence rates.

\begin{lemma}
\label{lem}
Let $\gamma_n=c_\gamma n^{-\alpha}$ with $\alpha>1/2$. Under Assumptions~1--4, for every $p\geq 1$, there exists a finite explicit constant $K_p>0$, given by equation~\eqref{eq:Kp} such that:
\[
\mathbb{E}\left[\|m_n-m\|^{2p}\right]
\leq K_p.
\]
\end{lemma}

\begin{proof}
Set
\[
A:=\|m_n-m\|^2,\qquad
B :=-2\gamma_{n+1}\langle g'_{n+1},m_n-m\rangle,\qquad
C :=\gamma_{n+1}^2\|g'_{n+1}\|^2.
\]
By the multinomial formula,
\begin{align*}
\|m_{n+1}-m\|^{2p}
&=(A+B+C)^p =: T_1+T_2+T_3,
\end{align*}
where $T_1 := \sum_{i=0}^{p-1} \frac{p!}{i!\,1!\,(p-1-i)!}\, A^i B\, C^{p-1-i}
      = p\,B\,(A+C)^{p-1},$ contains the terms with $i=1$, $T_2 :=A^p$, and $T_3 := (A+B+C)^p - A^p - p\,B\,(A+C)^{p-1}$.

For $T_1$, using
$
\mathbb{E}[g'_{n+1}\mid\mathcal{F}_n]
=\nabla\widetilde G(m_n),$
we get
\begin{align*}
\mathbb{E}[T_1\mid\mathcal{F}_n]
&=-2\gamma_{n+1}
\sum_{\substack{i+k=p-1}}
\frac{p!}{i!k!}
\|m_n-m\|^{2i}\gamma_{n+1}^{2k}
\left\langle \nabla \widetilde{G}(m_n),m_n-m\right\rangle.
\end{align*}
By convexity,
$\left\langle\nabla \widetilde{G}(m_n),m_n-m\right\rangle\ge0,$ and therefore
$\mathbb{E}[T_1\mid\mathcal{F}_n]\le0.$ 

It remains to control $T_3$. Since $\|g'_{n+1}\|\le1$, the Cauchy--Schwarz inequality gives
\[
|B|^j
\le
2^j\gamma_{n+1}^j\|m_n-m\|^j,
\qquad
C^k\le\gamma_{n+1}^{2k}.
\]
Hence, for every $(i,j,k)$ such that
$i+j+k=p$, $j\neq1$ and $i\neq p$,$A^i|B|^jC^k \le 2^j\|m_n-m\|^{2i+j} \gamma_{n+1}^{j+2k}.$ Combining the above estimates yields
\begin{align*}
|T_3|
&\le
\sum_{\substack{i+j+k=p \\ j \neq 1,\, i \neq p}}
\binom{p}{i,j,k} \|m_n - m\|^{2i + j}
\gamma_{n+1}^{j + 2k}
\end{align*}
We now analyze the exponents. Since $i+j+k=p$ with $i \neq p$ and $j \neq 1$, we have $2i + j \le 2p - 2j$ and $j + 2k \ge 2$.
Let $\mathcal{I}_p := \left\{(i,j,k) \in \mathbb{N}^3 : i+j+k=p,\; j \neq 1,\; i \neq p \right\}.$
The cardinality of $\mathcal{I}_p$ is finite and depends only on $p$. Therefore, since for all $x \ge 0$ and all $0 \le q \le r$, $x^q \le 1 + x^r$

From the previous bounds, for each $(i,j,k) \in \mathcal{I}_p$, we have
\[
\|m_n - m\|^{2i + j} \le 1 + \|m_n - m\|^{2p},
\quad
\gamma_{n+1}^{j + 2k} \le \gamma_{n+1}^2 \operatorname{max}  \{ 1, c_{\gamma}^{j + 2k - 2} \}.
\]

Hence,
\begin{align*}
|T_3|
&\le
\sum_{(i,j,k)\in \mathcal{I}_p}
\binom{p}{i,j,k} \|m_n - m\|^{2i + j}
\gamma_{n+1}^{j + 2k} 2^j \\
&\le
\sum_{(i,j,k)\in \mathcal{I}_p}
\binom{p}{i,j,k} \gamma_{n+1}^2
\left(1 + \|m_n - m\|^{2p}\right) \operatorname{max}  \{ 1, c_{\gamma}^{j + 2k - 2} \} 2^j .
\end{align*}
Since $\gamma_{n+1}^2$ and $\left(1 + \|m_n - m\|^{2p}\right)$ do not depend on $(i,j,k)$, they can be factored out of the sum:
\begin{align*}
|T_3|
&\le
\gamma_{n+1}^2
\left(1 + \|m_n - m\|^{2p}\right)
\sum_{(i,j,k)\in \mathcal{I}_p} \binom{p}{i,j,k} 2^j \operatorname{max}\{ 1, c_{\gamma}^{j + 2k - 2} \}.
\end{align*}
We distinguish two cases.

\proofparagraph{Case 1: $c_\gamma \le 1$.}
One has: 
\[
\max \{ 1,  c_\gamma^{j+2k-2}\} = 1.
\]
Then:
\[
\sum_{(i,j,k)\in \mathcal{I}_p} \binom{p}{i,j,k} 2^j \operatorname{max} \{ 1, c_{\gamma}^{j + 2k - 2} \} \le 4^p
\]

\proofparagraph{Case 2: $c_\gamma > 1$.} 
In this case:
\begin{align*}
\sum_{(i,j,k)\in \mathcal{I}_p} \binom{p}{i,j,k} 2^j  c_{\gamma}^{j + 2k - 2} &\le  \sum_{(i,j,k)\in \mathcal{I}_p} \binom{p}{i,j,k} 2^j  c_{\gamma}^{j + 2k - 2} \\
&\le c_{\gamma}^{-2} ( 1 + 2c_{\gamma} + c_{\gamma}^{2})^p \\
&= c_{\gamma}^{-2}(1 + c_{\gamma})^{2p}
\end{align*}

\proofparagraph{Conclusion.}
Therefore: 
\[
\sum_{(i,j,k)\in \mathcal{I}_p} \binom{p}{i,j,k} 2^j  c_{\gamma}^{j + 2k - 2}  \le 4^p 1_{c_{\gamma} \le 1} + 1_{c_{\gamma} > 1} c_{\gamma}^{-2}(c_{\gamma} + 1)^{2p} =: W_p
\]
Combining the estimates for $T_1$, $T_2$, and $T_3$, we obtain
\begin{align*}
\mathbb{E}\!\left[
\|m_{n+1}-m\|^{2p}\mid\mathcal{F}_n
\right]
&\le
\left(1+W_p\gamma_{n+1}^2\right)
\|m_n-m\|^{2p}
+W_p\gamma_{n+1}^2.
\end{align*}
Taking expectations and iterating, we get
\begin{align*}
\mathbb{E}\left[\|m_{n+1}-m\|^{2p}\right]
&\le
\prod_{j=1}^{n}
(1+W_p\gamma_j^2)
\left[
\mathbb{E}\left[\|m_0-m\|^{2p}\right]
+W_p\sum_{j=1}^{n}\gamma_j^2
\right].
\end{align*}
Since $1+x\le e^x$,
\[
\prod_{j=1}^{n}(1+W_p\gamma_j^2)
\le
\exp\left(W_p\sum_{j=1}^{n}\gamma_j^2\right).
\]
For $\gamma_j=c_\gamma j^{-\alpha}$ with $\alpha>\frac12$,
$\sum_{j=1}^{n}\gamma_j^2 \le \frac{2\alpha c_\gamma^2}{2\alpha-1}.$
Therefore,
\begin{equation}
\mathbb{E}\left[\|m_n-m\|^{2p}\right]
\le
\exp\left(
\frac{2\alpha W_p c_\gamma^2}{2\alpha-1}
\right)
\left[
\mathbb{E}\left[\|m_0-m\|^{2p}\right]
+
\frac{2\alpha W_p c_\gamma^2}{2\alpha-1}
\right] =: K_p
\label{eq:Kp}
\end{equation}
\end{proof}

\subsubsection{Proof of Proposition \ref{prop:convergenceRateL4}}
From
\[
m_{n+1}-m=m_n-m-\gamma_{n+1}g'_{n+1},
\]
we have
\begin{align*}
\|m_{n+1}-m\|^4
&\le
\|m_n-m\|^4
+4\gamma_{n+1}^2
\langle g'_{n+1},m_n-m\rangle^2
+\gamma_{n+1}^4 -4\gamma_{n+1}
\langle g'_{n+1},m_n-m\rangle
\|m_n-m\|^2 \\
&+2\gamma_{n+1}^2\|m_n-m\|^2
-4\gamma_{n+1}^3
\langle g'_{n+1},m_n-m\rangle .
\end{align*}
Since $\|g'_{n+1}\| \le 1$ taking the conditional expectation with respect to $\mathcal F_n$, gives
\begin{align*}
\mathbb E\!\left[
\|m_{n+1}-m\|^4\mid\mathcal F_n
\right]
&\le
\|m_n-m\|^4 -4\gamma_{n+1}
\langle\nabla\widetilde G_*(m_n),m_n-m\rangle
\|m_n-m\|^2
\\ 
&\quad
+6\gamma_{n+1}^2\|m_n-m\|^2
+\gamma_{n+1}^4.
\end{align*}

\proofparagraph{Control of $6\gamma_{n+1}^2\|m_n-m\|^2$.} 
Young's inequality gives, for every $\varepsilon>0$,
\[
6\gamma_{n+1}^2\|m_n-m\|^2
\le
6\varepsilon\|m_n-m\|^4
+\frac{6}{4\varepsilon}\gamma_{n+1}^4.
\]
Choose
$\varepsilon = \frac{\beta_{n+1}\gamma_{n+1}}{3}.$
Then,
$6\gamma_{n+1}^2\|m_n-m\|^2 \le 2\beta_{n+1}\gamma_{n+1}\|m_n-m\|^4 + \frac{9}{2} \frac{\gamma_{n+1}^3}{\beta_{n+1}}.$
Therefore,
\begin{align*}
\mathbb E\!\left[
\|m_{n+1}-m\|^4\mid\mathcal F_n
\right]
&\le
(1+2\gamma_{n+1}\beta_{n+1})
\|m_n-m\|^4
-4\gamma_{n+1}
\langle\nabla\widetilde G(m_n),m_n-m\rangle
\|m_n-m\|^2
+\frac92\frac{\gamma_{n+1}^3}{\beta_{n+1}}.
\end{align*}

\proofparagraph{Control of $\langle\nabla\widetilde G_*(m_n),m_n-m\rangle$.}
By continuity of the Hessian, there exists $r^*>0$ such that, for every
$h\in\mathcal B(m,r^*) := \{ h \in \mathbb{R}^d : \|h - m \| \le r^*\}$,
\[
\langle
\mathcal{J}^*(h)(h-m),h-m
\rangle
\ge
\frac{\lambda_{\min}^*}2\|h-m\|^2.
\]
Using the integral form of the gradient, we obtain
\[
\langle \nabla \tilde G(m_n), m_n - m \rangle \ge \langle \operatorname{D} \tilde G_*(m_n), m_n - m \rangle
=
\int_0^1
\langle \mathcal{J}^* (m + t(m_n-m))(m_n-m), m_n-m\rangle dt.
\]
If
$\|m_n-m\|\le r^*,$
then the whole segment joining $m$ to $m_n$ belongs to
$\mathcal B(m,r^*)$,  yields:
\[
\langle \nabla \widetilde G(m_n),m_n-m\rangle
\ge
\frac{\lambda_{\min}^*}2\|m_n-m\|^2.
\]
If instead
$\|m_n-m\|>r^*,$
then $\frac{r^*}{\|m_n-m\|}\le1.$
Restricting the integral to
$(0,r^*/\|m_n-m\|)$, we obtain
\begin{align*}
\langle\operatorname{D}\widetilde G_*(m_n),m_n-m\rangle
&\ge
\int_0^{r^*/\|m_n-m\|}
\frac{\lambda_{\min}^*}2
\|m_n-m\|^2\,dt
\\
&=
\frac{\lambda_{\min}^*r^*}{2}
\|m_n-m\|\\
&\ge \beta_n \|m_n - m\|^2
\end{align*}
with:
\[
v_n:=r^*n^\beta,
\qquad
\beta_n
:=
\frac{r^*\lambda_{\min}^*}{2v_n}
=
\frac{\lambda_{\min}^*}2n^{-\beta}.
\]
Thus, for
$
\|m_n-m\|\le v_n,
$
we have
$
\langle\nabla\widetilde G(m_n),m_n-m\rangle \mathbf{1}_{\{\|m_n - m\| \le v_n\}}
\ge
\beta_n\|m_n-m\|^2 \mathbf{1}_{\{\|m_n - m\| \le v_n\}}.
$

\proofparagraph{Control outside $\{\|m_n-m\|\le v_n\}$.}
Decompose
\[
1
=
\mathbf 1_{\{\|m_n-m\|\le v_n\}}
+
\mathbf 1_{\{\|m_n-m\|>v_n\}}.
\]
On the second event, for $p\ge2$,
\[
\|m_n-m\|^4
\mathbf 1_{\{\|m_n-m\|>v_n\}}
\le
\frac{\|m_n-m\|^{2p}}{v_n^{2p-4}}.
\]
Hence, using:
$
\mathbb E[\|m_n-m\|^{2p}]\le K_p,
$
one has:
\[
\mathbb E\!\left[
\|m_n-m\|^4
\mathbf 1_{\{\|m_n-m\|>v_n\}}
\right]
\le
\frac{K_p}{v_n^{2p-4}}.
\]Taking expectations in the previous conditional inequality and setting
$\eta_n := \mathbb E[\|m_n-m\|^4]$, $A_0:=2^{2p-4}$ and:
\[
\nu_n
:=
\frac{9}{2}\frac{\gamma_n^2}{\beta_n^2}
+
\frac{K_p\,A_0}{\beta_n v_n^{2p-4}}
(1+2\gamma_1\beta_1).
\]
yields
\begin{align*}
\eta_{n+1}
&\le
(1-2\gamma'_{n+1})\eta_n
+
\frac92\frac{\gamma_{n+1}^3}{\beta_{n+1}}
+
K_p\frac{\gamma_{n+1}}{v_n^{2p-4}}(1+2\gamma_{n+1}\beta_{n+1})\\
&\le
(1-2\gamma'_{n+1})\eta_n
+
\,\gamma'_{n+1}\nu_{n+1},
\end{align*}
with $A_0:=2^{2p-4}$. Indeed, for $n\ge1$,
\[
\frac{1}{v_n^{2p-4}}
\le
2^{2p-4}\frac{1}{v_{n+1}^{2p-4}},
\qquad
1+2\gamma_{n+1}\beta_{n+1}
\le
1+2\gamma_1\beta_1.
\]

\proofparagraph{Application of Proposition~\ref{prop:prop2}.}
Since
$
2\gamma_{n+1}'
=
c_\gamma\lambda^*_{\min}
(n+1)^{-(\alpha+\beta)},
$
we choose
$n_0 = \left\lceil
(c_\gamma\lambda^*_{\min})^{1/(\alpha+\beta)}\right\rceil$ Then, applying proposition~\ref{prop:prop2} yields:
\begin{align*}
\eta_n
&\le
\exp\!\left(- \frac{c_{\gamma}}{2} n^{1 - (\alpha + \beta)}\right)\exp\!\left( \frac{c_{\gamma}}{2} (n_0 + 1)^{1 - (\alpha + \beta)}\right)
\left(\sum_{k=n_0 + 1}^{n}\gamma'_k \nu_k  + \eta_{n_0}\right)  
+ \frac{1}{2}\nu_{\left\lceil \frac{n}{2} \right\rceil -1}.
\end{align*}
One has: 
\begin{align*}
    \sum_{k=n_0 + 1}^{n}\frac{\gamma'_k \gamma_k^2}{\beta_k^2} &\le \frac{2 c_{\gamma}^3(3 \alpha -  \beta)}{\lambda^*_{\text{min}}(3 \alpha -  \beta - 1) } =: M_1 \\
    \sum_{k=n_0 + 1}^{n}  \frac{\gamma'_k}{\beta_k v_k^{2p-4}}
&\le \frac{c_\gamma}{(r^*)^{2p-4}}
\frac{\alpha+\beta(2p-4)}
{\alpha+\beta(2p-4)-1}
=: M_2.
\end{align*}
Moreover, for all $n\ge3$,
\[
\begin{aligned}
\nu_{\lceil n/2\rceil-1}
&=
\frac{18c_\gamma^2}{(\lambda^*_{\min})^2}
\left\lceil\frac n2-1\right\rceil^{-2\alpha+2\beta}
+
K_p\,A_0(1+c_\gamma\lambda^*_{\min})
\frac{2r^{*(4-2p)}}{\lambda^*_{\min}}
\left\lceil\frac n2-1\right\rceil^{-\beta(2p-5)}.
\end{aligned}
\]
Define:
\begin{align*}
R_n &:= \exp\!\left(-\frac{c_\gamma}{2}n^{1-(\alpha+\beta)}\right)
\exp\!\left(\frac{c_\gamma}{2}(n_0+1)^{1-(\alpha+\beta)}\right)
\left(\frac{9}{2}M_1 + K_p\,A_0(1+2\gamma_1\beta_1)M_2\right)\\
&+ \frac{1}{2} 
\Bigg[ \frac{18c_\gamma^2}{(\lambda^*_{\min})^2}
\left\lceil\frac n2-1\right\rceil^{-2\alpha+2\beta}
+ K_p\,A_0(1+c_\gamma\lambda^*_{\min})
\frac{2r^{*(4-2p)}}{\lambda^*_{\min}}
\left\lceil\frac n2-1\right\rceil^{-\beta(2p-5)} \Bigg].
\end{align*}

\proofparagraph{Conclusion.}
Therefore,
\[
\mathbb{E} \left[ \|m_n - m \|^4 \right] \le \frac{C^*}{(n + 1)^{2\alpha - 2 \beta}}
\]
where
\begin{equation}
\label{eq:Cstar}
C^*:=\sup_{n\ge0}\left\{\widetilde R_n(n+1)^{2 \alpha - 2 \beta}\right \},
\qquad
\widetilde R_n:=
\begin{cases}
K_2,& \text{if } n\le2,\\
R_n,& \text{if } n\ge3.
\end{cases}
\end{equation}
and taking $p$ such that: $(2p - 5) \beta > 2 \alpha - 2\beta$. Thus, fixing $\alpha, \beta$, one just has to take $p$ sufficiently large.

\subsubsection{Proof of Theorem~\ref{thm:convergenceRateL2}}

Notice that: 

\begin{align*}
     \|m_{n+1} - m\|^2     &\le  \|m_n - m\|^2   - 2 \gamma_{n + 1} \langle g_{n+1}^{\prime}, m_n - m \rangle + \gamma_{n+1}^2
\end{align*}

Taking the conditional expectation with respect to $\mathcal{F}_n$ one has: 

\begin{align*}
\mathbb E\!\left[\|m_{n+1}-m\|^2\mid\mathcal F_n\right]
&\le
\|m_n-m\|^2
-
2\gamma_{n+1}
\langle\nabla\widetilde G(m_n),m_n-m\rangle
+
\gamma_{n+1}^2.
\end{align*}

\proofparagraph{Control of $\langle\nabla\widetilde G(m_n),m_n-m\rangle$.}
Since $\operatorname{D}\widetilde G^*(m)=0$, one has:
\[
\operatorname{D}\widetilde  G^*(m_n)
=
\mathcal J^*(m)(m_n-m)+\delta_n^*,
\]
where
\[
\delta_n^*
=
\int_0^1
\bigl(\mathcal J^*(m+t(m_n-m))-\mathcal J^*(m)\bigr)dt\,(m_n-m),
\]
Using lemma 5.1 in \cite{cardot2017online}, one has:

\begin{equation*}
\|\delta_n^*\|
\le
L_*\|m_n-m\|^2.
\label{eq:Letoile}    
\end{equation*}
where $L_* := 6 \sum_{j = 1}^k \mathbb{P} \left[ S = s_j^* \right] \mathbb{E} \left[ \frac{1}{\| P_{s_j^*}(X_{n + 1} - m_n \|^2 } \right] \le 6 C_2^* $, with $C_2^*$ the constant defined as in assumption 4.
Now denote:

\begin{equation*}
    \lambda_{\min}^* = \lambda_{\min}(\mathcal J_*(m))
    \label{eq:lambdaminstar}
\end{equation*}
Since $\mathcal J^*(m)$ is symmetric positive definite with smallest eigenvalue $\lambda_{\min}^*>0$:

\[
\langle\mathcal J^*(m)(m_n-m),m_n-m\rangle
\ge
\lambda_{\min}^*\|m_n-m\|^2.
\]
Moreover, by Cauchy--Schwarz,
\[
\langle\delta_n^*,m_n-m\rangle
\ge
-\|\delta_n^*\|\,\|m_n-m\|
\ge
-L_*\|m_n-m\|^3.
\]
Hence:
\[
\langle\operatorname{D}\widetilde G^*(m_n),m_n-m\rangle
\ge
\lambda_{\min}^*\|m_n-m\|^2
-
L_*\|m_n-m\|^3.
\]
Young's inequality with parameter $\varepsilon>0$ gives
\[
L_*\|m_n-m\|^3
\le
\frac{\varepsilon}{2}\|m_n-m\|^2
+
\frac{L_*^2}{2\varepsilon}\|m_n-m\|^4.
\]
Choosing $\varepsilon=\lambda_{\min}^*$, we obtain
\[
\langle\nabla\widetilde G(m_n),m_n-m\rangle
\ge
\langle\operatorname{D}\widetilde G^*(m_n),m_n-m\rangle
\ge
\frac{\lambda_{\min}^*}{2}\|m_n-m\|^2
-
\frac{L_*^2}{2\lambda_{\min}^*}\|m_n-m\|^4.
\]
Injecting this lower bound into the conditional recursion yields
\[
\begin{aligned}
\mathbb E\!\left[
\|m_{n+1}-m\|^2\mid\mathcal F_n
\right]
&\le
\bigl(1-\gamma_{n+1}\lambda_{\min}^*\bigr)
\|m_n-m\|^2
+
\gamma_{n+1}\frac{L_*^2}{\lambda_{\min}^*}
\|m_n-m\|^4
+
\gamma_{n+1}^2.
\end{aligned}
\]

\proofparagraph{Application of Proposition~\ref{prop:prop2}.}
Let $\psi_n := \mathbb{E}\big[\|m_n - m\|^2\big]$.
From the previous derivation, $\psi_n$ satisfies the recursion
\[
\psi_{n+1}
\le
(1 - \lambda^*_{\min}\gamma_{n+1})\psi_n
+ \nu_{n+1}\gamma_{n+1},
\]
where $\nu_{n+1} = L_*^2 \frac{C^* (n + 1)^{2 \beta - 2 \alpha}}{\lambda^*_{\min}}
+ \gamma_{n+1}.$
We are thus in the framework of Proposition~\ref{prop:prop2}. Taking 
$n_0 := \max \left\{ \left\lceil (\lambda^*_{\min} c_\gamma)^{1/\alpha} - 1 \right\rceil,\, 0 \right\}.$
allows us to apply proposition~\ref{prop:prop2}:
\begin{align*}
\psi_n
\le
&\exp\!\left(
-\frac{\lambda^*_{\min}}{4}c_{\gamma} n^{1 - \alpha}
\right)
\exp\!\left(
\frac{\lambda^*_{\min}}{4}c_{\gamma} (n_0+1)^{1 - \alpha}
\right)
\Bigg[
\sum_{k=n_0 + 1}^{n}\gamma_k \nu_k + \psi_{n_0} \Bigg] 
& + \frac{1}{\lambda^*_{\min}}\nu_{\left\lceil \frac{n}{2} \right\rceil -1}.
\end{align*}


Using the definition of $\nu_k$, the two terms in
$\sum_{k=n_0+1}^{n}\gamma_k\nu_k$ are controlled separately.
Under the condition $3\alpha-2\beta>1$, we obtain
\[
\sum_{k=n_0+1}^{n}\gamma_k\nu_k
\le
\frac{c_\gamma L_*^2C^*}{\lambda^*_{\min}}
\frac{3\alpha-2\beta}{3\alpha-2\beta-1}
+
c_\gamma^2
\frac{2\alpha}{2\alpha-1}.
\]
Moreover,
\[
 \frac{1}{\lambda_{\min}^*} 
\nu_{\left\lceil n/2\right\rceil-1}
\le
 \frac{1}{\lambda_{\min}^*} 
\left(
\frac{L_*^2C^*2^{2\alpha-2\beta}}{\lambda_{\min}^*(n+1)^{2\alpha - 2\beta}}
+
\frac{2^\alpha c_\gamma}{(n+1)^{\alpha}}
\right).
\]
Thus, the first term is uniformly bounded in $n$, while the second decays at rate $O(n^{-\alpha})$.

\proofparagraph{Conclusion.}
We now gather all estimates with explicit constants. 
Hence, we obtain for $n \ge 3$
\begin{align*}
\mathbb{E}\big[\|m_n - m\|^2\big]
&\le
\exp\!\left(
-\frac{\lambda_{\min}^* c_\gamma}{4}
\Bigl[n^{1-\alpha} - (n_0+1)^{1-\alpha}\Bigr]
\right)
\left(
\frac{3 \alpha - 2 \beta}{3 \alpha - 2 \beta - 1}\frac{c_{\gamma} L\,C^*}{\lambda_{\min}^*}
+
c_\gamma^2 \frac{2\alpha}{2\alpha - 1}
+ K_2
\right)
\\
&\qquad +
\left(\frac{1}{\lambda_{\min}^*}+c_\gamma\right)
\left(
\frac{L_*^2C^*2^{2\alpha-2\beta}}{\lambda_{\min}^*(n+1)^{2\alpha - 2\beta}}
+
\frac{2^\alpha c_\gamma}{(n+1)^{\alpha}}
\right)
\end{align*}
Define

\begin{equation}\label{eq:Rprime}
\begin{split}
R^{\prime}_n
:={}&
\exp\!\left(
-\frac{\lambda_{\min}^*c_\gamma}{4}
\bigl[n^{1-\alpha}-(n_0+1)^{1-\alpha}\bigr]
\right)
\left(
\frac{3\alpha-2\beta}{3\alpha-2\beta-1}
\frac{c_\gamma L^2C^*}{\lambda_{\min}^*}
+
c_\gamma^2\frac{2\alpha}{2\alpha-1}
+
K_2
\right)
\\
&+
 \frac{1}{\lambda_{\min}^*} 
\left(
\frac{L_*^2C^*2^{2\alpha-2\beta}}{\lambda_{\min}^*(n+1)^{2\alpha - 2\beta}}
+
\frac{2^\alpha c_\gamma}{(n+1)^{\alpha}}
\right).
\end{split}
\end{equation}

Therefore,
\[
\mathbb{E} \left[ \|m_n - m \|^2 \right] \le \frac{C^{**}}{(n + 1)^{\alpha}}
\]
where
\begin{equation}
\label{eq:Cstarstar}
C^{**}:=\sup_{n\ge0}\left\{\widetilde R^{\prime}_n(n+1)^{- \alpha}\right\},
\qquad
\widetilde R^{\prime}_n:=
\begin{cases}
K_2,& \text{if } n\le2,\\
R^{\prime}_n,& \text{if } n\ge3.
\end{cases}
\end{equation}

\subsection{Proofs of Section 5}
\subsubsection{Proof of Theorem~\ref{thm:convergenceL2averaged}}
\proofparagraph{Decomposition of the algorithm.}
The recursive algorithm admits the following decomposition:
\[
m_{n+1}-m
=
(I_d-\gamma_{n+1}\tilde{H})(m_n-m)
+\gamma_{n+1}\xi_{n+1}
-\gamma_{n+1}\delta_n,
\]
where
\begin{equation*}
\tilde{H}= \nabla^2 \tilde{G}(m), \qquad
\widetilde{\delta}_n:=\nabla\tilde{G}(m_n)-\tilde{H}(m_n-m),
\label{eq:tildeHtildedelta}    
\end{equation*}

and
\[
\xi_{n+1}:=-g'_{n+1}+\nabla\tilde{G}(m_n).
\]

\begin{remark}\label{rem:comparison}
Set
\begin{equation*}
    \widetilde\lambda_{\min}:=\lambda_{\min}(\widetilde H)
    \label{eq:lambdamintilde}
\end{equation*}
Assumptions 4 and 5 yield the matrix
comparison, in the Loewner order,
\[
\mathcal J^*(m)\preceq \widetilde H,
\]
i.e. $\widetilde H-\mathcal J_*(m)$ is positive semidefinite. In particular, $\widetilde H$ is symmetric positive definite and
invertible, and
\[
\frac{1}{\widetilde\lambda_{\min}}
\le
\frac{1}{\lambda_{\min}^*}.
\]
Consequently, the decomposition
\[
m_{n+1}-m
=
(I_d-\gamma_{n+1}\widetilde H)(m_n-m)
+\gamma_{n+1}\xi_{n+1}
-\gamma_{n+1}\widetilde\delta_n,
\]
with
\[
\widetilde\delta_n:=\nabla\widetilde G(m_n)-\widetilde H(m_n-m),
\qquad
\xi_{n+1}:=-g'_{n+1}+\nabla\widetilde G(m_n),
\]
is well defined, and the linear part is governed by the smallest
eigenvalue \(\widetilde\lambda_{\min}\).\end{remark}
\noindent
Let $U_k=m_k-m$. Then,
\[
\tilde{H}U_k
=
\frac{U_k-U_{k+1}}{\gamma_{k+1}}
+\xi_{k+1}
-\widetilde{\delta}_k.
\]
Summing this identity over $k=0,\ldots,n$, and dividing by $n+1$ yields
\[
\tilde{H}\Bigl(\underbrace{\frac{1}{n+1}\sum_{k=0}^{n}U_k}_{\bar{m}_n - m}\Bigr)
=
R_{1,n}
+\frac{1}{n+1}\sum_{k=0}^{n}\xi_{k+1}
-R_{2,n},
\]
where
\[
R_{1,n}
:=
\frac{1}{n+1}
\sum_{k=0}^{n}
\frac{U_k-U_{k+1}}{\gamma_{k+1}},
\qquad
R_{2,n}
:=
\frac{1}{n+1}
\sum_{k=0}^{n}\widetilde{\delta}_k.
\]

\proofparagraph{Use of Minkowski's inequality.}
Throughout, for a random vector $Z$ lying in    $\mathbb R^d$, we denote by
$\|Z\|_{L^2}$ its $L^2$-norm, defined by
\[
\|Z\|_{L^2}
=
\left(
\mathbb E\bigl[\|Z\|^2\bigr]
\right)^{1/2},
\]
where $\|\cdot\|$ stands for the Euclidean norm on $\mathbb R^d$. Multiplying the previous identity by $\tilde H^{-1}$ and applying Minkowski's inequality, we obtain
\[
\left(\mathbb{E} \left[\left\|
\overline{m}_n - m
\right\|^{2} \right]\right)^{1/2}
\le
\|\tilde H^{-1}R_{1,n}\|_{L^2}
+
\left\|
\tilde H^{-1}\frac{1}{n+1}\sum_{k=0}^{n}\xi_{k+1}
\right\|_{L^2}
+
\|\tilde H^{-1}R_{2,n}\|_{L^2}.
\]
One has to control three terms: $\|\tilde H^{-1}R_{1,n}\|_{L^2}$, $\left\|
\tilde H^{-1}\frac{1}{n+1}\sum_{k=0}^{n}\xi_{k+1}
\right\|_{L^2}$, and $\|\tilde H^{-1}R_{2,n}\|_{L^2}$. 

\proofparagraph{Control of $\|\tilde H^{-1} R_{1,n}\|_{L^2}$.}
Applying Abel's transform yields:
\[
(n+1)R_{1,n}
=
\sum_{k=1}^n \left(\gamma_{k+1}^{-1}-\gamma_k^{-1}\right)U_k
+ \gamma_1^{-1}U_0
- \gamma_{n+1}^{-1}U_{n+1}.
\]
Hence,
\[
R_{1,n}
=
\frac{1}{n+1}
\left(
\sum_{k=1}^n \left(\gamma_{k+1}^{-1}-\gamma_k^{-1}\right)U_k
+ \gamma_1^{-1}U_0
- \gamma_{n+1}^{-1}U_{n+1}
\right).
\]
Multiplying by $\tilde H^{-1}$ and taking $L^2$ norms yields, by Minkowski's inequality,

\begin{align*}
\left(\mathbb E\left[\|\widetilde H^{-1}R_{1,n}\|^2\right]\right)^{1/2}
&\le
\frac{1}{(n+1)\widetilde{\lambda}_{\min}}
\Bigg(
\sum_{k=1}^n
\left|\gamma_{k+1}^{-1}-\gamma_k^{-1}\right|
\left(\mathbb E\left[\|U_k\|^2\right]\right)^{1/2}
\\
&\qquad
+ \gamma_1^{-1}\sqrt{\mathbb{E}\left[\|U_0\|^2 \right]}
+ \gamma_{n+1}^{-1}\left(\mathbb E\left[\|U_{n+1}\|^2\right]\right)^{1/2}
\Bigg).
\end{align*}
Using the mean value inequality,
\[
\left|\gamma_{k+1}^{-1}-\gamma_k^{-1}\right|
\le
\frac{\alpha}{c_\gamma} k^{\alpha-1},
\qquad
\gamma_k^{-1} = c_\gamma^{-1} k^\alpha,
\]
we obtain
\begin{align*}
\left(\mathbb E \left[\|\tilde H^{-1}R_{1,n}\|^2 \right]\right)^{1/2}
&\le
\frac{1}{(n+1)\widetilde{\lambda}_{\min}}
\Bigg(
\frac{\alpha}{c_\gamma}
\sum_{k=1}^n k^{\alpha-1}
\left(\mathbb E\|U_k\|^2\right)^{1/2}
\\
&\qquad
+ \gamma_1^{-1}\sqrt{\mathbb{E}\left[\|U_0\|^2 \right]}
+ \gamma_{n+1}^{-1}\left(\mathbb E\left[\|U_{n+1}\|^2 \right]\right)^{1/2}
\Bigg).
\end{align*}
We now use Theorem~\ref{thm:convergenceRateL2},
\[
\mathbb{E}\left[\|U_k\|^2\right]\leq \frac{C^{**}}{k^\alpha},
\]
to obtain
\begin{align*}
\left(
\mathbb{E}\left[\|\tilde H^{-1}R_{1,n}\|^2\right]
\right)^{1/2}
&\leq
\frac{1}{(n+1)\widetilde{\lambda}_{\min}}
\Bigg(
\frac{2\sqrt{C^{**}}}{c_\gamma}
n^{\alpha/2}
+
\gamma_1^{-1}\sqrt{\mathbb{E}\left[\|U_0\|^2 \right]}
+
\gamma_{n+1}^{-1}
\sqrt{C^{**}(n+1)^{-\alpha}}
\Bigg).
\end{align*}
Since
\[
\gamma_{n+1}^{-1}
=
c_\gamma^{-1}(n+1)^\alpha,
\]
the last term is bounded by
\[
\gamma_{n+1}^{-1}
\sqrt{C^{**}(n+1)^{-\alpha}}
=
\frac{\sqrt{C^{**}}}{c_\gamma}(n+1)^{\alpha/2}.
\]
Hence,

\begin{align*}
\left(
\mathbb{E}\left[\left\|\tilde H^{-1}R_{1,n}\right\|^2\right]
\right)^{1/2}
&\leq
\frac{1}{(n+1)\widetilde{\lambda}_{\min}}
\left(
\frac{3\sqrt{C^{**}}}{c_\gamma}(n+1)^{\alpha/2}
+
\frac{\sqrt{\mathbb{E}\left[\|U_0\|^2 \right]}}{c_\gamma}
\right)
\\
&=
\frac{1}{\widetilde{\lambda}_{\min}(n+1)^{1-\alpha/2}}
\left(
\frac{3\sqrt{C^{**}}}{c_\gamma}
+
\frac{\sqrt{\mathbb{E}\left[\|U_0\|^2 \right]}}{c_\gamma (n+1)^{\alpha/2}}
\right)
\\
&\leq
\frac{1}{\widetilde{\lambda}_{\min}(n+1)^{1-\alpha/2}}
\left(
\frac{3\sqrt{C^{**}}}{c_\gamma}
+
\frac{\sqrt{\mathbb{E}\left[\|U_0\|^2 \right]}}{c_\gamma}
\right)
.
\end{align*}

\proofparagraph{Control of $\left\|\tilde H^{-1}\frac{1}{n+1}\sum_{k=0}^{n}\xi_{k+1}\right\|_{L^2}$.}
We have:
\begin{align*}
\mathbb{E}\left[
\left\|
\tilde H^{-1}
\frac{1}{n+1}
\sum_{k=0}^{n}\xi_{k+1}
\right\|^2
\right]
&=
\frac{1}{(n+1)^2}
\mathbb{E}
\left[
\left\|
\tilde H^{-1}
\sum_{k=0}^{n}\xi_{k+1}
\right\|^2
\right].
\end{align*}
Since $(\xi_{k+1})_{k\geq0}$ is a martingale difference sequence,
the cross terms vanish and therefore
\begin{align*}
\mathbb{E}
\left[
\left\|
\tilde H^{-1}
\sum_{k=0}^{n}\xi_{k+1}
\right\|^2
\right]
&=
\sum_{k=0}^{n}
\operatorname{Tr}
\left(
\tilde H^{-1}
\mathbb{E}
\left[
\xi_{k+1}\xi_{k+1}^{\top}
\right]
\tilde H^{-1}
\right)
\end{align*}
Denote: $\tilde{\Sigma}(m_n) := \mathbb{E} \left[\xi_{n+1}\xi_{n+1}^{\top} \mid \mathcal{F}_n \right]$. Let us control $\mathbb{E} \left[ \xi_{k + 1} \xi_{k + 1}^{\top} \right]$. One has:

\begin{align*}
  \mathbb{E} \left[ \xi_{k + 1} \xi_{k + 1}^{\top} \right] &= \mathbb{E} \left[\tilde{\Sigma}(m_k)\right] -  \tilde{\Sigma}(m) + \tilde{\Sigma}(m)   
\end{align*}
Then, it comes
\begin{align*}
    \mathbb{E} \left[ \left\|  \tilde H^{-1}  \sum_{k=0}^{n}\xi_{k+1} \right\|^2 \right] & \leq n\text{Tr} \left( \tilde{H}^{-1}\tilde{\Sigma}(m) \tilde{H}^{-1} \right) + \sum_{k=0}^{n}\left\| \tilde{H}^{-1}\right\|_{op}^{2} \left\| \tilde{\Sigma}\left( m_{n} \right) - \tilde{\Sigma}(m) \right\|_{F} 
\end{align*}
Under Assumption \ref{assumption5} and with analogous calculus to the ones in\cite[Supplement, Section~G]{godichon2019online}, 
\[
\left\| \tilde{\Sigma}\left( m_{n} \right) - \tilde{\Sigma}(m) \right\|_{F}  \leq 4\tilde{C}_2 \left\| m_{n} - m \right\| .
\]
Then  theorem~\ref{thm:convergenceRateL2} yields:

\begin{align*}
\left\| \mathbb{E} \left[\widetilde{\Sigma}(m_k)\right] -  \widetilde{\Sigma}(m) \right\|_{F} & \leq  4 \widetilde{C}_2 \mathbb{E}\left[\|m_k - m\| \right]  \leq \frac{4 \widetilde{C}_2 \sqrt{C^{**}}}{(k+1)^{\alpha/2}} 
\end{align*}
Then, 
\[
\sum_{k=0}^{n}\left\| \tilde{H}^{-1}\right\|_{op}^{2} \left\| \tilde{\Sigma}\left( m_{n} \right) - \tilde{\Sigma}(m) \right\|_{F} \leq \frac{4\tilde{C}_{2}\sqrt{C^{**}}}{\tilde{\lambda}_{\min}^{2}}\sum_{k=0}^{n} (k+1)^{-\alpha/2} = \frac{8\tilde{C}_{2}\sqrt{C^{**}}}{(2-\alpha)\tilde{\lambda}_{\min}^{2}}(n+1)^{1-\alpha/2} 
\]
and we get:
\[
\begin{aligned}
\mathbb E\left[ \left\| \widetilde H^{-1}\frac{1}{n+1}\sum_{k=0}^{n}\xi_{k+1}  \right\|^2 \right]
& \leq 
\frac{1}{(n+1)}\text{Tr}\left( \tilde{H}^{-1}\tilde{\Sigma}(m)\tilde{H}^{-1} \right) + \frac{1}{(n+1)^{1+\alpha/2}}
\frac{8\tilde{C}_{2}\sqrt{C^{**}}}{(2-\alpha)\tilde{\lambda}_{\min}^{2}}
\end{aligned}
\]

\proofparagraph{Control of $\|\tilde{H}^{-1}R_{2,n}\|_{L^2}$.}
Recall that
\[
R_{2,n}
=
\frac{1}{n+1}\sum_{k=0}^{n}\delta^*_k,
\qquad
\widetilde{\delta}_k
=
\nabla\tilde{G}(m_k)-\tilde{H}(m_k-m).
\]
One has:

\begin{align*}
\left(\mathbb{E}\left[\|\tilde{H}^{-1}R_{2,n}\|^2\right]\right)
&\leq
\frac{1}{(n+1)^2\widetilde{\lambda}_{\min}^2}
\left(
\mathbb{E}
\left[
\left\|
\sum_{k=0}^{n}\widetilde{\delta}_k
\right\|^2
\right]
\right).
\end{align*}
Using the Minkowski inequality

we obtain
\begin{align*}
\sqrt{\mathbb{E}
\left[
\left\|
\sum_{k=0}^{n}\widetilde{\delta}_k
\right\|^2
\right]}
&\leq
\sum_{k=0}^{n}
\sqrt{\mathbb{E}\left[\|\widetilde{\delta}_k\|^2\right]}. \\
\end{align*}
With the help of Assumption \ref{assumption5}, 
denoting  $\widetilde{L} :=6\tilde{C}_{2} $, one has (see \cite{cardot2017online} for more details)

\begin{equation*}
\|\widetilde{\delta}_n\| 
\le
\widetilde{L} \|m_n-m\|^2.
\label{eq:Ltilde}    
\end{equation*}
Consequently, using Proposition~\ref{prop:convergenceRateL4}, one has:
\begin{align*}
\sqrt{\mathbb{E}\left[
\left\|\widetilde{H}^{-1}R_{2,n}\right\|^2
\right]}
&\leq
\frac{1}{(n+1) \widetilde{\lambda}_{\min}}
\sum_{k=0}^{n}
\sqrt{\mathbb{E}\left[\|\delta_k^*\|^2\right]}
\\
&\leq
\frac{1}{(n+1)\widetilde{\lambda}_{\min}}
\left[
\sum_{k=0}^{n}
\frac{
\sqrt{C^*}\widetilde{L}
}{
(k+1)^{(\alpha-\beta)}
}
\right]
\\
&=
\frac{\sqrt{C^*}\widetilde{L}}{(n+1)\widetilde{\lambda}_{\min}}
\sum_{k=0}^{n}
(k+1)^{-(\alpha-\beta)}
\\
&\leq
\frac{\sqrt{C^*}\widetilde{L}}{(n+1)\widetilde{\lambda}_{\min}}
\cdot
\frac{(n+1)^{1-\alpha+\beta}}{1-\alpha+\beta}
\\
&=
\frac{\sqrt{C^*}\widetilde{L}}{\widetilde{\lambda}_{\min}(1-\alpha+\beta)}
(n+1)^{-(\alpha-\beta)}
\end{align*}
The last inequality follows from the fact that $\alpha-\beta>1/2$.

\proofparagraph{Final bound for $\mathbb{E} \left[ \| \overline{m}_n - m\|^2 \right]$.} 
One has 
\begin{align}
\notag\sqrt{\mathbb{E} \left[ \| \overline{m}_n - m\|^2 \right] }& \le \frac{1}{\sqrt{(n + 1)}}\text{Tr}\left( \tilde{H}^{-1}\tilde{\Sigma}(m)\tilde{H}^{-1} \right) + \frac{1}{(n+1)^{1+\alpha/4}}\frac{8\tilde{C}_{2}\sqrt{C^{**}}}{(2-\alpha)\tilde{\lambda}_{\min}^{2}} \\
& + \frac{6\sqrt{C^*}\tilde{C}_{2}}{\widetilde{\lambda}_{\min}(1-\alpha+\beta)}
\frac{1}{(n+1)^{\alpha-\beta}} + \frac{1}{c_{\gamma}(n+1)^{1-\alpha/2}}\left(
3\sqrt{C^{**}}  +  \sqrt{\mathbb{E}\left[\|U_0\|^2 \right]}  \right).
\label{ineq:convaveragedL2}
\end{align}

\section{Proof of Proposition \ref{prop:symmetry-missing}}
\begin{proof}
For any $s\subset\{1,\ldots,d\}$, let
\[
E_s:=\operatorname{span}\{e_i:i\in s\},
\]
and recall that $P_s$ is the orthogonal projection from $\mathbb{R}^d$ onto
$E_s$.
Set
\[
U:=X-m.
\]
Since the distribution of $X$ is symmetric about $m$, we have
\[
U\overset{\mathcal L}{=}-U.
\]
Let $s\subset\{1,\ldots,d\}$ be such that
$\mathbb{P}[S=s]>0$, and let $A$ be a Borel subset of $E_s$.
By conditioning on $U$, we obtain
\[
\begin{aligned}
\mathbb{P}[P_sU\in A,S=s]
&=
\mathbb{E}\left[
    \mathbf{1}_{\{P_sU\in A\}}
    \mathbb{P}[S=s\mid U]
\right].
\end{aligned}
\]
Since $U\overset{\mathcal L}{=}-U$, it follows that
\[
\begin{aligned}
\mathbb{P}[P_sU\in A,S=s]
&=
\mathbb{E}\left[
    \mathbf{1}_{\{P_s(-U)\in A\}}
    \mathbb{P}[S=s\mid -U]
\right].
\end{aligned}
\]
By linearity of the orthogonal projection,
\[
P_s(-U)=-P_sU.
\]
Moreover, Condition~\eqref{eq:symmetric-mask} yields
\[
\mathbb{P}[S=s\mid U=u]
=
\mathbb{P}[S=s\mid U=-u]
\]
for almost every $u\in\mathbb{R}^d$. Therefore,
\[
\begin{aligned}
\mathbb{P}[P_sU\in A,S=s]
&=
\mathbb{E}\left[
    \mathbf{1}_{\{-P_sU\in A\}}
    \mathbb{P}[S=s\mid U]
\right]
\\
&=
\mathbb{P}[-P_sU\in A,S=s].
\end{aligned}
\]
Since
\[
\{-P_sU\in A\}
=
\{P_sU\in -A\},
\qquad
-A:=\{-x:x\in A\}\subset E_s,
\]
we obtain
\[
\mathbb{P}[P_sU\in A,S=s]
=
\mathbb{P}[P_sU\in -A,S=s].
\]
Dividing by $\mathbb{P}[S=s]>0$ gives
\[
\mathbb{P}[P_sU\in A\mid S=s]
=
\mathbb{P}[P_sU\in -A\mid S=s].
\]
Hence
\[
P_sU\mid\{S=s\}
\overset{\mathcal L}{=}
-P_sU\mid\{S=s\}.
\]
Finally, since
\[
P_sU=P_s(X-m)=P_sX-P_sm,
\]
we conclude that
\[
P_sX-P_sm\mid\{S=s\}
\overset{\mathcal L}{=}
P_sm-P_sX\mid\{S=s\}.
\]
Thus, conditionally on $\{S=s\}$, the $E_s$-valued random vector
$P_sX$ is symmetric about $P_sm$.
\end{proof}

\end{document}